\pdfoutput=1
\documentclass[11pt,a4paper]{article}
\usepackage[a4paper,margin=2.4cm]{geometry}
\usepackage[utf8]{inputenc}
\usepackage[T1]{fontenc}
\usepackage{lmodern}

\usepackage{amsmath,amssymb,amsthm}
\usepackage{booktabs,array}
\usepackage{enumitem}
\usepackage[hidelinks]{hyperref}
\usepackage{xcolor}
\usepackage{placeins}
\usepackage{needspace}
\usepackage{tikz}
\definecolor{dOne}{RGB}{0,0,0}
\definecolor{dTwo}{RGB}{31,119,180}
\definecolor{dMiss}{RGB}{214,39,40}
\newcommand{\Fix}{\operatorname{Fix}}

\theoremstyle{plain}
\newtheorem{theorem}{Theorem}
\newtheorem{lemma}[theorem]{Lemma}
\newtheorem{corollary}[theorem]{Corollary}
\newtheorem{proposition}[theorem]{Proposition}
\theoremstyle{definition}
\newtheorem{definition}[theorem]{Definition}
\theoremstyle{remark}
\newtheorem{remark}[theorem]{Remark}

\newcommand{\Aut}{\operatorname{Aut}}
\newcommand{\Dist}{\operatorname{Dist}}

\newcommand{\Z}{\mathbb{Z}}
\newcommand{\sub}{\mathbin{\div}}

\title{Distinguishing threshold and distinguishing colorings of circulant graphs via complements of the translation group}
\author{Souad Slimani\\ {\small Faculty of Mathematics, LaROMaD Laboratory, Maths \`a Modeler FDR,}\\ {\small University of Sciences and Technology Houari Boumediene (USTHB),}\\ {\small BP~32, El Alia, Bab Ezzouar, 16111 Algiers, Algeria}\\ {\small E-mail: \texttt{slimanisouad8@gmail.com}}}
\date{}

\begin{document}
\maketitle

\begin{abstract}
A vertex coloring of a graph is distinguishing if no non-identity automorphism preserves it. We study the number $\Phi_k$ of non-equivalent distinguishing colorings with at most $k$ colors and the distinguishing threshold $\theta$, the least $k$ such that every coloring with exactly $k$ colors is distinguishing. Our main result shows that, when the automorphism group of a graph contains a cyclic normal subgroup $T$ acting freely on the vertices, $\Phi_k$ can be computed from the subgroups that meet $T$ trivially. For circulant graphs whose automorphism group is the semidirect product of the translation group by a group $H$ of multipliers, these subgroups are described by $1$-cocycles, which gives a general formula for $\Phi_k$. In particular, $\Phi_k$ is $2/|H|$ times the corresponding number for the cycle when $H$ is a cyclic $2$-group. As applications, using the automorphism groups determined by Cockburn and Loeb and by Alspach, we determine $\theta$ and $\Phi_k$ in closed form for all connected two-generator circulant graphs and their subdivisions, for the powers of cycles, for all circulant graphs of prime order (with any number of generators, the Paley graphs included) and for the crown graphs, which include infinitely many circulant graphs whose translation group is not normal. The threshold of a circulant graph of prime order $p$ is $(p+3)/2$, except for the complete graph and its complement. Among two-generator circulant graphs, the threshold is new, to our knowledge, in particular for the graphs $C_n(1,a)$ with $a^2\equiv\pm1\pmod n$. We also correct a statement in the literature on the automorphism groups of the powers of cycles. All results were checked by computer.
\end{abstract}

\noindent\textbf{Keywords:} distinguishing coloring, distinguishing threshold, circulant graph, automorphism group, M\"obius inversion, $1$-cocycle.\par
\noindent\textbf{Math.\ Subj.\ Class.\ (2020):} 05C15, 05C25, 05C30, 05A15, 20B25.

\section{Introduction}

A vertex coloring of a graph $G$ is \emph{distinguishing} if no non-identity automorphism of $G$ preserves it, and the \emph{distinguishing number} $\Dist(G)$ is the least number of colors in such a coloring. This invariant was introduced by Albertson and Collins~\cite{AC}, in connection with a recreational problem of Rubin~\cite{Rub}. It has been studied for many classes of graphs, among them trees~\cite{Che,ASo}, hypercubes~\cite{BC} and Cartesian products~\cite{IK,IJK,FI08,FI12} (see~\cite{HIK} for Cartesian products in general). Edge colorings~\cite{KP} and partitions~\cite{ES} have also been used to break the symmetries of a graph.

Ahmadi, Alinaghipour and Shekarriz~\cite{AAS} introduced two finer invariants: the number $\Phi_k(G)$ of non-equivalent distinguishing colorings with at most $k$ colors (and the number $\varphi_k(G)$ of those with exactly $k$ colors), and the \emph{distinguishing threshold} $\theta(G)$, the least $k$ such that every coloring with exactly $k$ colors is distinguishing. The threshold was studied further in~\cite{SAT}, for graph operations in~\cite{STAS} and for Cartesian products in~\cite{AS-cart}; Issaadi, Slimani and Gravier~\cite{ISG} studied $\Dist$, $\varphi_k$ and $\theta$ together for some split graphs, and an edge version of $\theta$ was introduced in~\cite{AS-edge}.

For circulant graphs, Gravier, Meslem and Slimani~\cite{GMS} constructed a family of circulant graphs whose distinguishing numbers are pairwise distinct and do not depend on the order. Cockburn and Loeb~\cite{CL} determined the automorphism group, the determining number, the distinguishing number and the cost of $2$-distinguishing of every connected two-generator circulant graph $C_n(i,j)$ and of its subdivisions. Their work relies on the structure of circulant graphs: the isomorphism problem~\cite{Adam} (isomorphisms given by multipliers do not suffice in general~\cite{ET}, but they suffice when $n$ is square-free~\cite{Muz} and, more generally, when $\Z_n$ is a CI-group~\cite{Muz97,Muz98}), the automorphism groups of Cayley graphs of abelian groups~\cite{Mir} and of canonical double covers of circulants~\cite{FH}, edge-transitive tetravalent graphs~\cite{PW}, and Cartesian products of circulants~\cite{Vil}. Cockburn, Hatavets and Swartz~\cite{CHS} then studied twins and co-twins in vertex-transitive graphs, and in circulant graphs in particular; they showed that the twin-free, triangle-free, vertex-transitive graphs with co-twins are the crown graphs, and that $C_{10}(1,2)$ also has co-twins, contrary to a statement of~\cite{CL}.

Our main result is a reduction of the classical M\"obius inversion formula that counts the colorings with trivial stabilizer~\cite{Hall,Ker} (Lemma~\ref{lem:mobius}). If the automorphism group $A$ of a graph contains a cyclic normal subgroup $T$ that acts freely on the vertices, then the colorings with trivial stabilizer can be counted from the subgroups $K\le A$ with $K\cap T=1$ only, combined with M\"obius inversion on the divisors of $|T|$ (Theorem~\ref{lem:compl}). For a circulant graph, $T$ is the group of translations. It is normal in many cases, for instance for the twin-free two-generator circulant graphs other than $C_{10}(1,3)$~\cite{CL} and for the circulant graphs of prime order other than $K_p$ and its complement~\cite{Als}, and the automorphism group is then $\Z_n\rtimes H$ with $H\le\Z_n^*$. The subgroups $K$ with $K\cap T=1$ correspond to $1$-cocycles of the subgroups of $H$ with values in $\Z_n$, and conjugation by translations corresponds to coboundaries. This gives a general formula for $\Phi_k$ (Theorem~\ref{thm:general}), in which only the subgroups of $H$ of square-free exponent occur. The formula becomes explicit in several cases: $\Phi_k=\frac2{|H|}\Phi_k(C_n)$ when $H$ is a cyclic $2$-group (Corollary~\ref{cor:cyclic2}), and $\Phi_k$ is given by a closed formula when $|H|=4$ (Theorem~\ref{thm:H4}). For other groups $H$, Theorem~\ref{thm:general} reduces the computation of $\Phi_k$ to the description of the classes $Z^1(L)/B^1(L)$ for the subgroups $L\le H$ of square-free exponent. When $T$ is not normal, as for the crown graphs $K_q\times K_2$ with $q\ge5$, among them $C_{10}(1,3)$, and for the graphs $C_{2j}(i,j^{\sub\ell})$, we use direct arguments instead.

Once the automorphism group is known, the threshold follows from a count of cycles (Definition~\ref{def:theta}), and its determination is short. The main difficulty, and the main contribution of this paper, is the computation of~$\Phi_k$.

We then apply these results to four families.
\begin{itemize}[leftmargin=1.5em]
\item \emph{Two-generator circulant graphs.} Alikhani and Shekarriz~\cite{AS-cart} computed $\theta$ for Cartesian products; among the graphs $C_n(i,j)$, this gives $\theta$ for the prisms $C_m\,\square\,K_2$ ($m$ odd) and for the tori $C_p\,\square\,C_q$ ($p,q$ coprime). Using the automorphism groups of~\cite{CL}, we determine $\theta$ and $\Phi_k$ for all connected two-generator circulant graphs. To our knowledge, the threshold is new for the graphs $C_n(1,a)$ with $a^2\equiv\pm1\pmod n$, such as $C_{10}(1,3)$, $C_{13}(1,5)$, $C_{15}(1,4)$ and $C_{17}(1,4)$, and for the twin-free graphs with no generator coprime to $n$ that are not Cartesian products, the smallest being $C_{12}(2,3)$ (Remark~\ref{rem:earlier}).
\item \emph{Circulant graphs with more generators.} For the circulant graphs $C_p(S)$ of prime order, with any number of generators, $\theta(C_p(S))=(p+3)/2$ for all of them except $K_p$ and its complement, and $\Phi_k(C_p(S))$ depends only on $p$ and $|\Aut(\Z_p,S)|$ (Theorem~\ref{thm:prime}). This includes the Paley graphs of prime order (Corollary~\ref{cor:paley}). We also treat the crown graphs $K_q\times K_2$, which for $q$ odd are the circulant graphs $C_{2q}(1,3,\dots,q-2)$~\cite{CHS}: $\theta=2q-1$, and $\Phi_k$ is given in closed form (Proposition~\ref{prop:crown}).
\item \emph{Subdivisions} $C_n(i^{\sub\ell},j)$ and $C_n(i,j^{\sub\ell})$, for which the translation group still acts freely and is normal (Theorems~\ref{thm:sub} and~\ref{thm:H4sub}), and the graphs $C_{2j}(i,j^{\sub\ell})$, for which it is not normal and a reduction to labelings is used instead (Theorem~\ref{thm:half}).
\item \emph{Powers of cycles} $C_n(1,2,\dots,r)$: we improve the description of their automorphism groups given in~\cite{ASo2}, together with the resulting values of the distinguishing number, and we determine $\theta$ and~$\Phi_k$.
\end{itemize}

Section~\ref{sec:setting} fixes the notation and collects the tools, and Section~\ref{sec:H4} contains the main results. Section~\ref{sec:twogen} treats the graphs $C_n(i,j)$, Section~\ref{sec:struct} relates them to double covers and Cartesian products, and Section~\ref{sec:prime} treats circulant graphs with more generators: those of prime order and the crown graphs. Section~\ref{sec:powers} is devoted to the powers of cycles, and Sections~\ref{sec:sub} and~\ref{sec:half} to the subdivisions. The results are summarized in Section~\ref{sec:tables} and the computations are described in Section~\ref{sec:comp}.

\section{Setting, notation and tools}\label{sec:setting}

Let $\Z_n^*$ be the group of units of $\Z_n$. For $S\subseteq\Z_n\setminus\{0\}$ with $S=-S$, the circulant graph $C_n(S)$ has vertex set $\Z_n$, two vertices $a$ and $b$ being adjacent if $b-a\in S$; we write $C_n(s_1,\dots,s_r)$ for $C_n(\{\pm s_1,\dots,\pm s_r\})$, and $\Aut(\Z_n,S)=\{h\in\Z_n^*:hS=S\}$. Throughout, $0<i<j\le n/2$ and $\gcd(n,i,j)=1$, so that $C_n(i,j)$ is connected, $N$ denotes the number of vertices of the graph under consideration, and $H=\Aut(\Z_n,\{\pm i,\pm j\})$ as in~\cite{CL}. For the subdivisions, $\ell\ge1$ is the number of subdivision vertices and $g\in\{i,j\}$ the \emph{subdivided generator}; $H'=\{h\in H:\ hi\equiv\pm i,\ hj\equiv\pm j\}$. We write $\varepsilon=1$ if $\ell$ is odd and $\varepsilon=0$ if $\ell$ is even, and $\mu$ for the number-theoretic M\"obius function. For a statement $P$, $[P]=1$ if $P$ holds and $[P]=0$ otherwise, and $[k]=\{1,\dots,k\}$.

\begingroup Two distinct vertices $u,v$ are \emph{nonadjacent twins} if $N(u)=N(v)$ and \emph{adjacent twins} if $N[u]=N[v]$; a graph \emph{has twins} if it has adjacent or nonadjacent twins, and is \emph{twin-free} otherwise. Equivalently, $u$ and $v$ are twins if and only if the transposition $(u\,v)$ is an automorphism, that is, $N(u)\setminus\{v\}=N(v)\setminus\{u\}$. Being twins is an equivalence relation, since $(u\,w)=(v\,w)(u\,v)(v\,w)$; its classes are the \emph{twin classes}. Each twin class is a clique or an independent set: if $u,v,w$ lie in one class and $uv$ is an edge, applying $(v\,w)$ shows that $uw$ is an edge. A graph without nonadjacent twins is called \emph{vertex-determining}~\cite{FH}. For instance, $K_4=C_4(1,2)$ and $K_5=C_5(1,2)$ have twins but are vertex-determining. Following~\cite{CL,CHS}, two distinct vertices $u,v$ are \emph{co-twins} if $N[u]\cap N[v]=\emptyset$ and $N[u]\cup N[v]=V(G)$. In a $d$-regular graph of order $N$ with co-twins $u,v$, we have $N=|N[u]|+|N[v]|=2d+2$; for $C_n(i,j)$ this gives $n\in\{8,10\}$, and a direct check shows that, up to isomorphism, the connected two-generator circulant graphs with co-twins are $C_{10}(1,2)$ and $C_{10}(1,3)$, the co-twins being the pairs $\{a,a+5\}$ (see also~\cite[Example~10]{CHS}). The graph $C_{10}(1,3)$ is triangle-free; it is the crown graph $K_5\times K_2$, which explains its large automorphism group (Proposition~\ref{prop:crown}). The graph $C_{10}(1,2)$ has triangles; the neighborhood of a vertex induces a path on four vertices, so $|\Aut(C_{10}(1,2))|=2\cdot10=20$ by~\cite[Proposition~26]{CHS}, and $\Aut(C_{10}(1,2))=\Z_{10}\rtimes\{\pm1\}$, in accordance with~\ref{cl:aut} below.

{Following~\cite[Sections~1 and~7]{CL}, let $g\in\{i,j\}$ be the subdivided generator and $g'$ the other one. The graph $C_n(i^{\sub\ell},j)$ ($g=i$) or $C_n(i,j^{\sub\ell})$ ($g=j$) has the \emph{base vertices} $u_a$ and the \emph{subdivision vertices} $v_a^r$, $a\in\Z_n$, $1\le r\le\ell$. Each base vertex $u_a$ is adjacent to $u_{a+g'}$ and $u_{a-g'}$, and is joined to $u_{a+g}$ by the path $P_a=(u_a,v_a^1,\dots,v_a^\ell,u_{a+g})$, the path \emph{issued from $u_a$ along~$g$}. Thus $N=n(\ell+1)$, the subdivision vertices have degree~$2$, and the base vertices have degree~$4$, or~$3$ if $g'=n/2$ (then $u_{a+g'}=u_{a-g'}$). If $g=n/2$, the paths $P_a$ and $P_{a+g}$ both join $u_a$ and $u_{a+g}$, so that antipodal base vertices are joined by two internally disjoint paths: this is the derived graph of the voltage graph of~\cite[Section~7.2]{CL}, and it is the graph $C_{2j}(i,j^{\sub\ell})$ of Section~\ref{sec:half}.}

We use the following results, in our notation.
\begin{enumerate}[label=\textup{(CL\arabic*)},leftmargin=3.2em,itemsep=1pt]
\item\label{cl:twins} The connected graphs $C_n(i,j)$ with twins are $K_4=C_4(1,2)$, $K_5=C_5(1,2)$, $C_6(1,3)\cong K_{3,3}$, and the graphs with $i+j=n/2$, $n\ge6$. In the last family the twin classes are the pairs $\{a,a+n/2\}$, except for $C_8(1,3)\cong K_{4,4}$. \cite[Lemma~1]{CL}; see also~\cite[Lemma~11]{CHS}
\item\label{cl:H} $H=\Aut(\Z_n,\{\pm i,\pm j\})$ is either $\{\pm1\}$ or $\{\pm1,\pm t\}$ with $t^2\equiv\pm1$. If $h\in H$ satisfies $hi\equiv\pm i$ and $hj\equiv\pm j$ with equal signs, then $h=\pm1$. \cite[Lemmas~8,~9, Corollary~10]{CL}
\item\label{cl:aut} If $C_n(i,j)$ is connected, twin-free and not $C_{10}(1,3)$, then $\Aut(C_n(i,j))=\Z_n\rtimes H$, acting by $(s,h)\cdot a=s+ha$. \cite[Theorem~12]{CL}
\item\label{cl:sub} If $C_n(i,j)$ is connected, then $\Aut(C_n(i^{\sub\ell},j))$ and, when $j<n/2$, $\Aut(C_n(i,j^{\sub\ell}))$ equal $\Z_n\rtimes H'$, with $H'$ as above. Here $(s,h)$ maps $u_a$ to $u_{s+ha}$, and maps the path $P_a$ onto $P_{s+ha}$ in the same order if $hg\equiv g$, and onto $P_{s+ha-g}$ in reverse order if $hg\equiv-g$. This holds also when $C_n(i,j)$ has twins. \cite[Theorems~17 and~23]{CL}
\item\label{cl:dist} The subdivisions in~\ref{cl:sub} have distinguishing number~$2$. \cite[Theorems~22 and~24]{CL}
\item\label{cl:half} $\Aut(C_{2j}(i,j^{\sub\ell}))=B\rtimes D$, where $D=\Z_{2j}\rtimes\{\pm1\}$ acts by $(s,h)\cdot u_a=u_{s+ha}$, $(s,h)\cdot v_a^r=v_{s+ha}^r$, and $B=\langle\beta_a:a\in\Z_{2j}\rangle\cong\Z_2^{\,j}$, where $\beta_a=\beta_{a+j}$ maps $v_b^r$ to $v_{b+j}^{\ell+1-r}$ for $b\in\{a,a+j\}$ and fixes every other vertex. \cite[Theorem~26]{CL}
\end{enumerate}
\endgroup

\paragraph{Invariants.} A vertex coloring of $G$ is \emph{distinguishing} if no non-identity automorphism preserves it, and $\Dist(G)$ is the least number of colors of a distinguishing coloring~\cite{AC}. For $\sigma\in\Aut(G)$, $c(\sigma)$ denotes the number of cycles of $\sigma$, fixed points included.

\begin{definition}[\cite{AAS}]\label{def:phi}
Two colorings $c,c'\colon V(G)\to\{1,\dots,k\}$ are \emph{equivalent} if $c'=c\circ\sigma$ for some $\sigma\in\Aut(G)$. The number $\Phi_k(G)$ is the number of equivalence classes of distinguishing colorings of $G$ with colors in $\{1,\dots,k\}$, that is, using at most $k$ colors; $\varphi_k(G)$ is the number of equivalence classes of distinguishing colorings of $G$ using exactly $k$ colors.
\end{definition}

\begin{definition}[\cite{AAS,SAT}]\label{def:theta}
The \emph{distinguishing threshold} $\theta(G)$ is the least integer $k$ such that every coloring of $G$ with exactly $k$ colors is distinguishing. Equivalently~\cite{SAT}, $\theta(G)$ is one more than the maximum number of cycles in the cycle decomposition of a non-identity automorphism of $G$:
\[
\theta(G)=1+\max\{c(\sigma):\sigma\in\Aut(G)\setminus\{\mathrm{id}\}\},
\]
with $\theta(G)=1$ when $G$ is asymmetric.
\end{definition}

Indeed, a coloring fixed by $\sigma$ is constant on the cycles of $\sigma$, so it uses at most $c(\sigma)$ colors; conversely, for $k\le c(\sigma)$, coloring the cycles of $\sigma$ onto $\{1,\dots,k\}$ gives a coloring with exactly $k$ colors preserved by $\sigma$.

\begin{lemma}[\cite{SAT,AAS}]\label{lem:tools}
Let $G$ be a graph on $N$ vertices.
\begin{enumerate}[label=\textup{(\alph*)}]
\item $\Phi_k(G)=\sum_{i}\binom ki\varphi_i(G)$, hence $\varphi_k(G)=\sum_{i=0}^k(-1)^{k-i}\binom ki\Phi_i(G)$ and $\varphi_{\Dist(G)}=\Phi_{\Dist(G)}$.
\item For $k\ge\theta(G)$, $\varphi_k(G)=k!\,S(N,k)/|\Aut(G)|$, where $S(N,k)$ is a Stirling number of the second kind.
\end{enumerate}
\end{lemma}

Two further facts will be used repeatedly. For a non-identity $\sigma$ with $f(\sigma)$ fixed points, $c(\sigma)\le (N+f(\sigma))/2$, with equality if and only if $\sigma$ is an involution. Hence $\theta(G)=1+(N+F)/2$ whenever the maximum of $c$ is attained by an involution, where $F$ is the largest number of fixed points of an involution of $G$.

\begin{lemma}[M\"obius counting]\label{lem:mobius}
Let a finite group $A$ act on a finite set $X$. The number of points of $X$ with trivial stabilizer is $\sum_{K\le A}\mu(1,K)\,|\Fix_X(K)|$, and the number of $A$-orbits of such points is this number divided by $|A|$. In particular, for every graph $G$,
\[
\Phi_k(G)=\frac1{|\Aut(G)|}\sum_{K\le\Aut(G)}\mu(1,K)\,k^{|V(G)/K|},
\]
where $\mu(1,K)$ is the M\"obius function of the subgroup lattice and $|V(G)/K|$ the number of orbits of $K$. In the dihedral group $\Z_m\rtimes\{\pm1\}$, the subgroups are the rotation groups $T_d$ of order $d\mid m$ and the $m/d$ dihedral subgroups of order $2d$ containing $T_d$, and $\mu(1,T_d)=\mu(d)$, $\mu(1,{\Delta})=-d\,\mu(d)$ for such a dihedral subgroup ${\Delta}$.
\end{lemma}

\begin{proof}
For $K\le A$, let $g(K)=|\Fix_X(K)|$ and let $h(K)$ be the number of points whose stabilizer is exactly $K$. Then $g(K)=\sum_{L\ge K}h(L)$, so M\"obius inversion gives $h(1)=\sum_K\mu(1,K)g(K)$. Since $A$ acts freely on the points with trivial stabilizer, each of their orbits has $|A|$ elements. For colorings $V\to[k]$, $g(K)=k^{|V/K|}$, because a coloring is fixed by $K$ if and only if it is constant on the $K$-orbits.

The interval $[1,T_d]$ is the subgroup lattice of a cyclic group of order $d$, so $\mu(1,T_d)=\mu(d)$. For a dihedral subgroup ${\Delta}$ of order $2d$, we argue by induction on $d$; for $d=1$, $\mu(1,{\Delta})=-1$. If $d\ge2$, the subgroups of ${\Delta}$ are the $T_e$, $e\mid d$, and, for each $e\mid d$, $d/e$ dihedral subgroups of order $2e$. Hence
\[
0=\sum_{K\le {\Delta}}\mu(1,K)=\sum_{e\mid d}\mu(e)-\sum_{e\mid d,\,e<d}\frac de\,e\,\mu(e)+\mu(1,{\Delta})=0+d\,\mu(d)+\mu(1,{\Delta}),
\]
so $\mu(1,{\Delta})=-d\,\mu(d)$.
\end{proof}

\begin{lemma}[twin reduction]\label{lem:twins}
Let every twin class of $G$ have exactly $m\ge2$ vertices, and assume that the twin classes are either all cliques or all independent sets (this holds when $G$ is vertex-transitive). Let $\widehat G$ be the twin quotient graph. Then $\Phi_k(G)=\Phi_{\binom km}(\widehat G)$.
\end{lemma}

\begin{proof}
 Twins have the same neighbors outside their class, so two classes are either completely joined or not joined at all, and $\widehat G$ is well defined. Let $\pi\colon\Aut(G)\to\Aut(\widehat G)$ be the induced map. Every $\psi\in\Aut(\widehat G)$ lifts: choose a bijection from each class $X$ onto $\psi(X)$; the union of these bijections preserves adjacency between classes because $\psi$ does, and inside classes because all classes are of the same type. The kernel of $\pi$ consists of the permutations preserving every class, all of which are automorphisms, so $\ker\pi=S_m^{N/m}$. (Without the assumption on the type of the classes, $\pi$ need not be onto; see Remark~\ref{rem:CL13}.)
A coloring $c$ of $G$ is distinguishing if and only if it is injective on each twin class and the induced coloring of $\widehat G$ by $m$-subsets of colors (``packets'', as in Theorem~4 of~\cite{CL}) is distinguishing. Two such colorings are equivalent if and only if their induced packet colorings are equivalent under $\Aut(\widehat G)$, because the kernel permutes the vertices inside each class freely.
\end{proof}

For vertex-transitive graphs, the structure of $\Aut(G)$ described in the proof, with kernel $S_m^{N/m}$ and image $\Aut(\widehat G)$, is also obtained in~\cite[Proposition~6]{CHS}, where $\Aut(G)\cong S_m^{N/m}\rtimes\Aut(\widehat G)$ is derived from a theorem of Sabidussi, and the value $\Dist(G)=\min\{d:\binom dm\ge\Dist(\widehat G)\}$, which follows from the lemma, is~\cite[Theorem~4]{CHS}.

Recall also that a graph with twins has $\theta(G)=N$~\cite[Lemma~3.1]{AAS}, since exchanging two twins is an automorphism with $N-1$ cycles.

\begin{remark}[on {\cite[Lemma~13]{CL}}]\label{rem:CL13}
{Lemma~13 of~\cite{CL} is stated for an arbitrary graph whose vertices all lie in twin classes of size~$m$, but then the map $\pi\colon\Aut(G)\to\Aut(\widehat G)$ need not be onto. For $G=K_2\cup2K_1$ ($m=2$, $\widehat G=2K_1$), $|\Aut(G)|=4\ne(2!)^2\,|\Aut(\widehat G)|=8$, and $\Phi_2(G)=1\ne0=\Phi_1(\widehat G)$. The lemma holds when all twin classes are of the same type, as in Lemma~\ref{lem:twins}; this covers all its uses in~\cite{CL}, which concern vertex-transitive graphs.}
\end{remark}

We also need the cycle $C_m$ ($m\ge3$). By Lemma~\ref{lem:mobius},
\begin{equation}\label{eq:cycle}
\Phi_k(C_m)=\frac1{4m}\sum_{d\mid m}\mu(d)\Bigl(2k^{m/d}-m\,R_{m/d}(k)\Bigr),\qquad
R_q(k)=\begin{cases}2k^{(q+1)/2}, & q\text{ odd},\\ k^{q/2+1}+k^{q/2}, & q\text{ even},\end{cases}
\end{equation}
and $\theta(C_m)=\lfloor m/2\rfloor+2$, attained by a reflection~\cite{AAS}. For $k=2$, $\Phi_2(C_m)$ is the number of binary bracelets of length $m$ with trivial symmetry group.

\section{\texorpdfstring{Counting distinguishing colorings via complements}{Counting distinguishing colorings via complements}}\label{sec:H4}
{This section contains the main result of the paper. Lemma~\ref{lem:mobius} expresses $\Phi_k$ through the whole subgroup lattice of $\Aut(G)$, which is large and hard to describe in general. It is the case of trivial stabilizers of the inversion of Burnside's table of marks, which counts the orbits of a group action according to the conjugacy class of their stabilizers; see~\cite{Ker}. Theorem~\ref{lem:compl} shows that, when $\Aut(G)$ contains a cyclic normal subgroup $T$ acting freely on $V(G)$---for instance the translation group of a circulant graph, when it is normal---it suffices to know the subgroups that meet $T$ trivially; we have not found this reduction in the literature. For the groups $\Z_n\rtimes H$ of circulant graphs whose translation group is normal, these subgroups are described by $1$-cocycles (Proposition~\ref{prop:cocycles}), as in the classical description of the complements of an abelian normal subgroup~\cite{Rob}, since a subgroup $K$ with $K\cap T=1$ is a complement of $T$ in $KT$. This gives a general formula for $\Phi_k$ (Theorem~\ref{thm:general}). We make it explicit when $H$ is a cyclic $2$-group (Corollary~\ref{cor:cyclic2}) and when $|H|=4$ (Theorem~\ref{thm:H4}). The applications are given in Sections~\ref{sec:twogen}--\ref{sec:half}.

If $T$ is a cyclic group of order $n$ and $d\mid n$, then $T_d$ denotes the subgroup of $T$ of order~$d$. If $T$ is normal in a group $A$, then each $T_d$ is characteristic in $T$, hence normal in~$A$.
}

\begin{theorem}[complement reduction]\label{lem:compl}
Let a finite group $A$ act on a finite set $V$, and let $T$ be a cyclic normal subgroup of $A$ of order $n$ that acts freely on~$V$. Let $\mathcal P$ be the set of subgroups $K\le A$ with $K\cap T=1$. Then the number of colorings $V\to\{1,\dots,k\}$ with trivial stabilizer in $A$ is
\[
\sum_{K\in\mathcal P}\mu(1,K)\sum_{m\mid n}\mu(n/m)\,k^{o_m(K)},
\]
where $o_m(K)$ is the number of orbits of $K$ on the set $V/T_{n/m}$ of $T_{n/m}$-orbits, which has $m|V|/n$ elements.
\end{theorem}

\begin{proof}
Let $X$ be the set of colorings, $\mathrm{Stab}(c)$ the stabilizer of $c$ in $A$, and $X_0$ the set of colorings with $\mathrm{Stab}(c)\cap T=1$. Every coloring with trivial stabilizer lies in $X_0$, and $\mathrm{Stab}(c)\in\mathcal P$ for every $c\in X_0$. For $K\in\mathcal P$ let $g_0(K)=\#\{c\in X_0:K\le\mathrm{Stab}(c)\}$ and $h_0(K)=\#\{c\in X_0:\mathrm{Stab}(c)=K\}$. Then $g_0(K)=\sum_{K'\in\mathcal P,\ K'\ge K}h_0(K')$, so M\"obius inversion in the finite poset $\mathcal P$ gives $h_0(1)=\sum_{K\in\mathcal P}\mu_{\mathcal P}(1,K)\,g_0(K)$. Since every subgroup of a member of $\mathcal P$ belongs to $\mathcal P$, the interval $[1,K]$ of $\mathcal P$ is the subgroup lattice of $K$, so $\mu_{\mathcal P}(1,K)=\mu(1,K)$.

Fix $K\in\mathcal P$. The stabilizer in $T$ of a coloring fixed by $K$ is one of the subgroups $T_d$, $d\mid n$, and $\mu(T_1,T_d)=\mu(d)$ in the subgroup lattice of the cyclic group~$T$. M\"obius inversion in this lattice gives
\[
g_0(K)=\sum_{d\mid n}\mu(d)\,\#\{c:\ K\le\mathrm{Stab}(c),\ T_d\le\mathrm{Stab}(c)\}=\sum_{d\mid n}\mu(d)\,k^{|V/KT_d|},
\]
because $KT_d$ is a subgroup ($T_d$ is normal) and a coloring is fixed by $KT_d$ if and only if it is constant on its orbits. The orbits of $KT_d$ are unions of $T_d$-orbits and correspond to the orbits of $K$ on $V/T_d$, and $|V/T_d|=|V|/d$ since $T$ acts freely. Putting $m=n/d$ gives the formula.
\end{proof}

{\begin{remark}\label{rem:special}
If $A=T$, then $\mathcal P=\{1\}$, and Theorem~\ref{lem:compl} gives the number $\sum_{m\mid n}\mu(n/m)\,k^m$ of colorings of $\Z_n$ with trivial stabilizer under rotations. If $A$ is the dihedral group $\Z_n\rtimes\{\pm1\}$ acting on $\Z_n$, it gives back formula~\eqref{eq:cycle} (take $H=\{\pm1\}$ in Theorem~\ref{thm:general} below). The theorem also applies to graphs that are not Cayley graphs, as long as their automorphism group has a cyclic normal subgroup acting freely; this is the case for the subdivisions of Section~\ref{sec:sub}.
\end{remark}

\paragraph{The groups $\Z_n\rtimes H$.} Let $n\ge3$, let $H\le\Z_n^*$, and let $A=\Z_n\rtimes H$, with $(s,h)(s',h')=(s+hs',hh')$, act faithfully on $\Z_n$ by $x\mapsto s+hx$. Let $T=\{(s,1):s\in\Z_n\}$ be the translation group and $\pi\colon A\to H$, $(s,h)\mapsto h$. The normalizer of $T$ in the symmetric group of $\Z_n$ is $\Z_n\rtimes\Z_n^*$. Hence, if $C_n(S)$ is a circulant graph in which $T$ is normal in $\Aut(C_n(S))$, then $\Aut(C_n(S))=\Z_n\rtimes H$ with $H=\Aut(\Z_n,S)=\{h\in\Z_n^*:hS=S\}$, and $-1\in H$ since $S=-S$. This holds for the twin-free graphs $C_n(i,j)$ other than $C_{10}(1,3)$, by~\ref{cl:aut}, and for the circulant graphs of prime order other than $K_p$ and its complement (Section~\ref{sec:prime}).

For $L\le H$, a \emph{$1$-cocycle} on $L$ is a map $\sigma\colon L\to\Z_n$ with $\sigma(hh')=\sigma(h)+h\,\sigma(h')$ for all $h,h'\in L$. The $1$-cocycles form an additive group $Z^1(L)$, which contains the subgroup $B^1(L)$ of \emph{coboundaries} $\delta_x\colon h\mapsto(1-h)x$, $x\in\Z_n$. For $m\mid n$ and $(s,h)\in A$, the map $x\mapsto s+hx$ of $\Z_m$ is well defined, and its fixed points are the solutions of $(1-h)x\equiv s\pmod m$. Their number is
\[
f_m(s,h)=\gamma\,[\gamma\mid s],\qquad \gamma=\gcd(m,1-h);
\]
in particular $f_m(0,1)=m$.

\begin{proposition}[complements and cocycles]\label{prop:cocycles}
Let $\mathcal P$ be the set of subgroups $K\le A=\Z_n\rtimes H$ with $K\cap T=1$.
\begin{enumerate}[label=\textup{(\alph*)}]
\item The members of $\mathcal P$ are the groups $K_\sigma=\{(\sigma(h),h):h\in L\}$ with $L\le H$ and $\sigma\in Z^1(L)$, and $K_\sigma\cong L$.
\item Conjugation by the translation $(x,1)$ maps $K_\sigma$ to $K_{\sigma+\delta_x}$. Hence the class of $K_\sigma$ under conjugation by translations is $\{K_{\sigma'}:\sigma'\in\sigma+B^1(L)\}$, and it has $|B^1(L)|=n/\#\{x\in\Z_n:(1-h)x\equiv0\text{ for all }h\in L\}$ elements.
\item $\mu(1,K_\sigma)=\mu(1,L)$. This number is $0$ unless every Sylow subgroup of $L$ is elementary abelian, and then $\mu(1,L)=\prod_p(-1)^{r_p}p^{\binom{r_p}2}$, where $p^{r_p}$ is the order of the Sylow $p$-subgroup of~$L$~\cite{Hall}.
\end{enumerate}
\end{proposition}

\begin{proof}
(a) If $K\cap T=1$, then $\pi$ is injective on $K$, so for each $h\in L=\pi(K)$ there is a unique $\sigma(h)$ with $(\sigma(h),h)\in K$; closure under products, $(\sigma(h),h)(\sigma(h'),h')=(\sigma(h)+h\sigma(h'),hh')$, is the cocycle identity. Conversely, a cocycle satisfies $\sigma(1)=0$, so $K_\sigma$ is a finite set containing the identity and closed under products, hence a subgroup, and $K_\sigma\cap T=1$.

(b) We have $(x,1)(\sigma(h),h)(-x,1)=(\sigma(h)+(1-h)x,h)$. Distinct cocycles give distinct subgroups, and $x\mapsto\delta_x$ is a homomorphism from $\Z_n$ onto $B^1(L)$ whose kernel consists of the $x$ with $(1-h)x\equiv0$ for all $h\in L$.

(c) The interval $[1,K_\sigma]$ is the subgroup lattice of $K_\sigma\cong L$. Since $L\le\Z_n^*$ is abelian, it is the direct product of its Sylow subgroups, its subgroup lattice is the direct product of their subgroup lattices, and the M\"obius function of a direct product of posets is the product of the M\"obius functions. For a $p$-group $P$, Hall~\cite{Hall} showed that $\mu(1,P)=(-1)^rp^{\binom r2}$ if $P$ is elementary abelian of order $p^r$, and $\mu(1,P)=0$ otherwise.
\end{proof}

\begin{theorem}[groups $\Z_n\rtimes H$]\label{thm:general}
Let $G$ be a graph with vertex set $\Z_n$, $n\ge3$, and $\Aut(G)=\Z_n\rtimes H$ acting by $x\mapsto s+hx$. For $L\le H$, $\sigma\in Z^1(L)$ and $m\mid n$, put
\[
o_m(\sigma)=\frac1{|L|}\sum_{h\in L}f_m(\sigma(h),h).
\]
Then
\[
\Phi_k(G)=\frac1{n|H|}\sum_{L\le H}\mu(1,L)\sum_{\sigma\in Z^1(L)}\ \sum_{m\mid n}\mu(n/m)\,k^{o_m(\sigma)}.
\]
Moreover $o_m(\sigma)$ depends only on $\sigma+B^1(L)$, so the sum over $\sigma$ can be taken over a set of representatives of $Z^1(L)/B^1(L)$, each term being multiplied by $|B^1(L)|$.
\end{theorem}

\begin{proof}
Apply Theorem~\ref{lem:compl} with $V=\Z_n$ and the translation group $T$, which acts freely; then $V/T_{n/m}=\Z_m$, with the induced action. By Proposition~\ref{prop:cocycles}(a) and~(c), the members of $\mathcal P$ are the groups $K_\sigma$, with $\mu(1,K_\sigma)=\mu(1,L)$. By Burnside's lemma, $K_\sigma$ has $o_m(\sigma)$ orbits on $\Z_m$. Conjugate subgroups have the same number of orbits, which gives the last statement by Proposition~\ref{prop:cocycles}(b). Finally, $\Aut(G)$ acts freely on the colorings with trivial stabilizer, and $\Phi_k(G)$ is their number divided by $|\Aut(G)|=n|H|$.
\end{proof}

\begin{corollary}[cyclic $2$-groups]\label{cor:cyclic2}
In Theorem~\ref{thm:general}, if $H$ is cyclic of order $2^a$, $a\ge1$, then $\Phi_k(G)=\frac2{|H|}\,\Phi_k(C_n)$ and $\varphi_k(G)=\frac2{|H|}\,\varphi_k(C_n)$ for every $k$.
\end{corollary}

\begin{proof}
Since $G$ is a circulant graph, $-1\in H$, and $-1$ is the only involution of the cyclic group $H$. By Proposition~\ref{prop:cocycles}(c), $\mu(1,L)\ne0$ only for $L=1$ and $L=\{\pm1\}$. These are also the subgroups $L$ with $\mu(1,L)\ne0$ for the group $\Z_n\rtimes\{\pm1\}=\Aut(C_n)$, with the same cocycles and the same numbers of orbits. Hence the triple sum of Theorem~\ref{thm:general} is the same for $G$ and for $C_n$, and $n|H|\,\Phi_k(G)=2n\,\Phi_k(C_n)$. The statement for $\varphi_k$ follows from Lemma~\ref{lem:tools}(a).
\end{proof}

\paragraph{The case $|H|=4$.} Let $H=\{\pm1,\pm t\}$ have order~$4$. If $t^2\equiv-1$, then $H\cong\Z_4$ and Corollary~\ref{cor:cyclic2} applies. If $t^2\equiv1$, then $H\cong\Z_2^2$, and the subgroups $L$ with $\mu(1,L)\ne0$ are $1$ ($\mu=1$), the three subgroups $\{1,h\}$, $h\in\{-1,t,-t\}$ ($\mu=-1$), and $H$ ($\mu=2$). Elements of $\Z_n$ are represented by integers; when $n$ is even, $t$ is odd. We put
\[
g_+=\gcd(n,1+t),\qquad g_-=\gcd(n,1-t),\qquad {\eta}=\frac{g_+g_-}{n}.
\]
}

\begin{table}[ht]
\centering\small
\begin{tabular}{@{}llcc@{}}
\toprule
$L$ & representatives & class size $|B^1(L)|$ & number of classes\\\midrule
$\{1,-1\}$ & $s=0$; also $s=1$ if $n$ is even & $n/\gcd(n,2)$ & $\gcd(n,2)$\\
$\{1,t\}$, $t^2\equiv1$ & $s=0$; also $s=g_-/2$ if ${\eta}=2$ & $n/g_-$ & ${\eta}$\\
$\{1,-t\}$, $t^2\equiv1$ & $s=0$; also $s=g_+/2$ if ${\eta}=2$ & $n/g_+$ & ${\eta}$\\
$H$, $t^2\equiv1$ & $(0,0)$; also $(0,n/2)$ if $n$ is even, & $n/\gcd(n,2)$ & ${\eta}\gcd(n,2)$\\
 & and $(1,\frac{1-t}2)$, $(1,\frac{1-t}2+\frac n2)$ if ${\eta}=2$ & & \\
\bottomrule
\end{tabular}
\caption{Representatives of $Z^1(L)/B^1(L)$ for the subgroups $L\ne1$ with $\mu(1,L)\ne0$ of a group $H=\{\pm1,\pm t\}$ of order~$4$ (Lemma~\ref{lem:classes}). A representative $s$ stands for the cocycle $h\mapsto s$ on $L=\{1,h\}$, and $(a,b)$ for the cocycle on $H$ with $\sigma(-1)=a$ and $\sigma(t)=b$.}
\label{tab:classes}
\end{table}

\begin{lemma}[cocycles when $|H|=4$]\label{lem:classes}
\begin{enumerate}[label=\textup{(\alph*)}]
\item For $h\in H\setminus\{1\}$ with $h^2\equiv1$, the cocycles on $\{1,h\}$ are the maps $h\mapsto s$ with $(1+h)s\equiv0$; there are $\gcd(n,1+h)$ of them.
\item Let $t^2\equiv1$. The cocycles on $H$ are the maps with $\sigma(-1)=a$, $\sigma(t)=b$ and $\sigma(-t)=a-b$, where $(a,b)\in Z$ and
\[
Z=\{(a,b)\in\Z_n^2:\ (1+t)b\equiv0,\ (1-t)a\equiv2b\}.
\]
Moreover ${\eta}\in\{1,2\}$, ${\eta}=2$ if and only if $n$ is even and $2n\mid t^2-1$, and $|Z|=g_+g_-={\eta} n$.
\item Representatives of $Z^1(L)/B^1(L)$ and the sizes $|B^1(L)|$ are given in Table~\ref{tab:classes}.
\end{enumerate}
\end{lemma}

\begin{proof}
(a) Here $\sigma(1)=0$ and $s=\sigma(h)$ must satisfy $\sigma(h^2)=s+hs=0$.

(b) By Proposition~\ref{prop:cocycles}(a), the cocycles on $H$ correspond to the subgroups $K\le A$ with $K\cap T=1$ and $\pi(K)=H$. Such a $K$ is isomorphic to $\Z_2^2$, so it is $\{1,x,y,xy\}$ for the elements $x=(a,-1)$ and $y=(b,t)$ of $K$ over $-1$ and $t$, which commute and satisfy $x^2=y^2=1$. Conversely, if $x=(a,-1)$ and $y=(b,t)$ commute and $x^2=y^2=1$, then $\{1,x,y,xy\}$ is such a subgroup. Now $x^2=1$ always, $y^2=((1+t)b,1)$, $xy=(a-b,-t)$ and $yx=(b+ta,-t)$; so the conditions are $(1+t)b\equiv0$ and $(1-t)a\equiv2b$, and then $xy=(a-b,-t)$.

For an odd prime $p$, $p$ divides at most one of $t\pm1$ (their difference is $2$) and $p^{v_p(n)}$ divides $(t-1)(t+1)$, so $v_p(g_+)+v_p(g_-)=v_p(n)$. Let $e=v_2(n)\ge1$. Then $t$ is odd, one of $t\pm1$ has $2$-adic valuation exactly~$1$ and the other has valuation $w\ge2$, and $e\le w+1$ because $2^e\mid t^2-1$. Hence $v_2(g_+g_-)=1+\min(e,w)$, which is $e+1$ if $w\ge e$ and $e$ if $w=e-1$. Thus ${\eta}\in\{1,2\}$, and ${\eta}=2$ if and only if $n$ is even and $w\ge e$, that is, $2^{e+1}\mid t^2-1$; since the odd part of $n$ divides $t^2-1$, this means $2n\mid t^2-1$.

The solutions $b$ of $(1+t)b\equiv0$ are the $g_+$ multiples of $n/g_+$. For such a $b$, the congruence $(1-t)a\equiv2b$ has a solution if and only if $g_-\mid2b$, and then it has exactly $g_-$ solutions. Since $\gcd(n/g_+,(1+t)/g_+)=1$ and $n\mid(1-t)(1+t)$, $n/g_+$ divides $1-t$, hence $g_-$. Moreover $2n/g_+=(2/{\eta})\,g_-$ is a multiple of $g_-$, so $g_-\mid2b$ for every such $b$, and $|Z|=g_+g_-={\eta} n$.

(c) By Proposition~\ref{prop:cocycles}(b), adding a coboundary $\delta_x$ maps $s$ to $s+(1-h)x$ for $L=\{1,h\}$. The class of $s$ is thus the coset $s+(1-h)\Z_n=s+\gcd(n,1-h)\Z_n$, of size $n/\gcd(n,1-h)$, so there are $\gcd(n,1+h)\gcd(n,1-h)/n$ classes. For $h=-1$ this is $\gcd(n,2)$, and the class of $s$ is determined by the parity of $s$ when $n$ is even. For $h=t$ there are ${\eta}$ classes; the solutions $s$ are the multiples of $n/g_+$, and if ${\eta}=2$, then $n/g_+=g_-/2$ is not a multiple of $g_-$, so $0$ and $g_-/2$ represent the two classes. The case $h=-t$ follows by exchanging $g_+$ and $g_-$.

For $L=H$, adding $\delta_x$ maps $(a,b)$ to $(a+2x,b+(1-t)x)$. The $x$ fixing $(a,b)$ are those with $2x\equiv0$ and $(1-t)x\equiv0$; there are $\gcd(n,2)$ of them, since $1-t$ is even when $n$ is even. So every class has $n/\gcd(n,2)$ elements and there are ${\eta} n/(n/\gcd(n,2))={\eta}\gcd(n,2)$ classes. If $n$ is odd, the class of $(0,0)$ is the only one. Let $n$ be even. Then the parity of $a$ is constant on each class. The pairs $(0,0)$ and $(0,n/2)$ lie in $Z$ and are not in the same class: the pairs in the class of $(0,0)$ are the $(2x,(1-t)x)$, and $2x\equiv0$ forces $x\in\{0,n/2\}$, hence $(1-t)x\equiv0\not\equiv n/2$. If ${\eta}=2$, then $2n\mid t^2-1$, so the pairs $(1,\frac{1-t}2)$ and $(1,\frac{1-t}2+\frac n2)$ lie in $Z$, since $(1+t)\frac{1-t}2=\frac{1-t^2}2\equiv0$ and $(1+t)\frac n2\equiv0$; they have odd first coordinate, and they are not in the same class by the same argument. We have found ${\eta}\gcd(n,2)$ pairwise distinct classes, hence all of them.
\end{proof}

\begin{theorem}[closed formula for $|H|=4$]\label{thm:H4}
Let $G$ be as in Theorem~\ref{thm:general}, with $H=\{\pm1,\pm t\}$ of order~$4$.
\begin{enumerate}[label=\textup{(\alph*)}]
\item If $t^2\equiv-1$, then $\Phi_k(G)=\frac12\,\Phi_k(C_n)$ and $\varphi_k(G)=\frac12\,\varphi_k(C_n)$ for every $k$, with $\Phi_k(C_n)$ given by~\eqref{eq:cycle}.
\item If $t^2\equiv1$, then $\Phi_k(G)=\frac1{4n}\sum_{m\mid n}\mu(n/m)\,B_m(k)$, where, with the representatives $R_L$ and the class sizes $c_L=|B^1(L)|$ of Table~\ref{tab:classes},
\[
B_m(k)=k^m-\sum_{h\in\{-1,t,-t\}}c_{\{1,h\}}\sum_{s\in R_{\{1,h\}}}k^{\frac{m+f_m(s,h)}2}+2c_H\sum_{(a,b)\in R_H}k^{\frac{m+f_m(a,-1)+f_m(b,t)+f_m(a-b,-t)}4}.
\]
In particular, if $n$ is odd, then
\[
B_m(k)=k^m-n\,k^{\frac{m+1}2}-g_+\,k^{\frac{m+\gcd(m,t-1)}2}-g_-\,k^{\frac{m+\gcd(m,t+1)}2}+2n\,k^{\frac{m+1+\gcd(m,t-1)+\gcd(m,t+1)}4}.
\]
\end{enumerate}
\end{theorem}

\begin{proof}
{(a) This is Corollary~\ref{cor:cyclic2}, since $H\cong\Z_4$. A direct argument is also short: if a coloring is fixed by some $\sigma=(s,\pm t)$, then it is fixed by $\sigma^2=(s(1\pm t),-1)$, a non-identity element of $\Z_n\rtimes\{\pm1\}$; so a coloring has trivial stabilizer in $\Aut(G)$ if and only if it has trivial stabilizer in $\Aut(C_n)$.

(b) Apply Theorem~\ref{thm:general}, with the values of $\mu(1,L)$ listed above and Lemma~\ref{lem:classes}. For $L=\{1,h\}$, $o_m(\sigma)=(m+f_m(\sigma(h),h))/2$; for $L=H$, $o_m(\sigma)=(m+f_m(a,-1)+f_m(b,t)+f_m(a-b,-t))/4$. This gives $B_m(k)$, since $|\Aut(G)|=4n$.} If $n$ is odd, then ${\eta}=1$, $c_{\{\pm1\}}=n$, $c_{\{1,t\}}=n/g_-=g_+$, $c_{\{1,-t\}}=g_-$, $c_H=n$, and all representatives are $0$ or $(0,0)$; moreover $f_m(0,-1)=1$, $f_m(0,t)=\gcd(m,t-1)$ and $f_m(0,-t)=\gcd(m,t+1)$.
\end{proof}

For instance, for $C_{15}(1,4)$ we have $t=4$, $g_+=5$, $g_-=3$, and for $k=2$ the brackets of Theorem~\ref{thm:H4}(b) are $B_1=16$, $B_3=16$, $B_5=16$ and $B_{15}=25\,216$, so that $\Phi_2=(16-16-16+25\,216)/60=420$, as in Table~\ref{tab:H4}. For $C_{13}(1,5)$ and $C_{17}(1,4)$, where $t^2\equiv-1$, Theorem~\ref{thm:H4}(a) gives $\Phi_2=252/2=126$ and $\Phi_2=3600/2=1800$.

\section{Two-generator circulant graphs \texorpdfstring{$C_n(i,j)$}{Cn(i,j)}}\label{sec:twogen}

\begin{theorem}[graphs with twins and co-twins]\label{thm:twins}
\begin{enumerate}[label=\textup{(\arabic*)}]
\item $C_n(1,2)=K_n$, $n\in\{4,5\}$:  $\Phi_k=\binom kn$, and $\varphi_n=1$.
\item $C_6(1,3)=K_{3,3}$:  $\Phi_k=\binom{\binom k3}{2}$. In particular $\varphi_4=6$.
\item $C_8(1,3)=K_{4,4}$:  $\Phi_k=\binom{\binom k4}{2}$. In particular $\varphi_5=10$.
\item $i+j=n/2$, $n\ne8$:  $\Phi_k=\Phi_{\binom k2}(C_{n/2})$, given by~\eqref{eq:cycle}. In particular $\varphi_3=\Phi_3(C_{n/2})$.
\item $C_{10}(1,3)\cong K_5\times K_2$ (co-twins): $\theta=9$ and
\[
\Phi_k=\frac12\left[\binom{k^2}{5}-\binom k5-\binom k3\binom k2-k\binom{\binom k2}{2}\right].
\]
In particular $\varphi_3=57$.
\end{enumerate}
\end{theorem}
In cases (1)--(4) the graphs have twins, so $\theta=N$~\cite[Lemma~3.1]{AAS}.

\begin{proof}
(1)--(4) follow from Lemma~\ref{lem:twins} (circulant graphs are vertex-transitive), with $(m,\widehat G)$ equal to $(n,K_1)$, $(3,K_2)$, $(4,K_2)$ and $(2,C_{n/2})$ respectively, by~\ref{cl:twins}, using $\Phi_q(K_1)=q$ and $\Phi_q(K_2)=\binom q2$. In~(4), $\widehat G=\mathrm{Cay}(\Z_{n/2},\{\pm i\})$, and $\gcd(i,n/2)$ divides $n$, $i$ and $j=n/2-i$, so $\gcd(i,n/2)=1$ and $\widehat G\cong C_{n/2}$ (with $C_3=K_3$ for $n=6$).

(5) The even and the odd vertices of $C_{10}(1,3)$ form the two sides of $K_{5,5}$, and the missing edges are the pairs $\{a,a+5\}$, so $C_{10}(1,3)\cong K_5\times K_2$. Apply Proposition~\ref{prop:crown} with $q=5$.
\end{proof}

\begin{theorem}[twin-free graphs]\label{thm:twinfree}
Let $C_n(i,j)$ be connected, twin-free in the sense of Section~\ref{sec:setting} and different from $C_{10}(1,3)$, so that $\Aut=\Z_n\rtimes H$ acting by $a\mapsto s+ha$, by~\ref{cl:aut}. The case $j=n/2$ (cubic graphs) is included. Put
\[
\gamma=\max\{\gcd(n,h-1): h\in H\setminus\{1\},\ h^2\equiv1\},
\]
so that $\gamma=\gcd(n,2)$ when $H=\{\pm1\}$.  Then the following hold, and in each case $\theta(C_n(i,j))=1+(n+\gamma)/2$.
\begin{enumerate}[label=\textup{(\arabic*)}]
\item if $H=\{\pm1\}$, then  $\Phi_k(C_n(i,j))=\Phi_k(C_n)$ for all $k$, given by~\eqref{eq:cycle}, and $\theta=\lfloor n/2\rfloor+2$;
\item if $H=\{\pm1,\pm t\}$ with $t^2\equiv1$ (this covers every graph with $|H|=4$ that is not edge-transitive, and the edge-transitive graphs with $t^2\equiv1$; see~\cite{PW} for tetravalent edge-transitive graphs), then $\theta=1+\bigl(n+\max\{\gcd(n,t-1),\gcd(n,t+1)\}\bigr)/2$;
\item if $H=\{\pm1,\pm t\}$ with $t^2\equiv-1$ (edge-transitive cases, $ti\equiv\pm j$), then $\theta=\lfloor n/2\rfloor+2$.
\end{enumerate}
In cases (2) and (3), $\Phi_k$ is given in closed form by Theorem~\ref{thm:H4}; in case~(3), $\Phi_k=\frac12\Phi_k(C_n)$. Values are listed in Table~\ref{tab:H4}. If $j=n/2$, then $H=\{\pm1\}$ and case~(1) applies.
\end{theorem}

\begin{proof}
By~\ref{cl:H}, every $h\in H$ satisfies $h^2\equiv\pm1$. If $j=n/2$, then $hj\equiv j\equiv-j$ and $hi\equiv\pm i$ for $h\in H$, so $h=\pm1$ by~\ref{cl:H}. Since $\Aut=\Z_n\rtimes H$, the graph is edge-transitive if and only if some $h\in H$ maps $i$ to $\pm j$. If $|H|=4$ and the graph is not edge-transitive, then $t$ preserves $\{\pm i\}$ and $\{\pm j\}$, so $t^2$ fixes $i$ and $j$, and $t^2\equiv1$ by~\ref{cl:H}; this justifies the parenthesis in~(2).

For $\sigma=(s,h)$ with $h\ne1$, the fixed points are the solutions of $(1-h)a\equiv s$, so there are $0$ or $\gcd(n,h-1)$ of them. If $h^2\equiv1$, then $(0,h)$ is an involution with exactly $\gcd(n,h-1)$ fixed points, and no element with the same $h$ has more cycles.

A translation $(s,1)$, $s\ne0$, has $\gcd(n,s)\le n/2$ cycles. If $h^2\equiv-1$, then $\sigma^2$ is a reflection, so it has at most $2$ fixed points, and $\sigma^4=\bigl(s(1+h)(1+h^2),h^4\bigr)=\mathrm{id}$ because $1+h^2\equiv0$; hence every cycle of $\sigma$ has length $1$, $2$ or $4$, and, for $n\ge6$,
\[
c(\sigma)\le f(\sigma)+\frac{f(\sigma^2)-f(\sigma)}2+\frac{n-f(\sigma^2)}4\le\frac{n+6}4<\Bigl\lfloor\frac n2\Bigr\rfloor+1.
\]

Now apply Definition~\ref{def:theta}. In case (1), $\Z_n\rtimes\{\pm1\}$ is, as a permutation group of $\Z_n$, exactly $\Aut(C_n)$, so the distinguishing colorings and their equivalence classes coincide with those of $C_n$. In case (2), $n$ divides $(t-1)(t+1)$, so $\max\{\gcd(n,t\mp1)\}\ge\sqrt n>2$ and the involutions $(0,\pm t)$ beat the reflections. In case~(3), $(\pm t)^2\equiv-1$, so the maximum is attained by the reflections and $\gamma=\gcd(n,2)$.
\end{proof}

\begin{remark}[earlier results]\label{rem:earlier}
{For the cubic graphs $C_n(i,n/2)$ with $\gcd(n,i)=2$, which are the prisms $C_{n/2}\,\square\,K_2$ ($n\equiv2\pmod4$), the value $\theta=\lfloor n/2\rfloor+2$ of Theorem~\ref{thm:twinfree}(1) also follows from~\cite[Theorem~4.1]{AS-cart}, and so does $\theta$ for the tori of Table~\ref{tab:H4} (Remark~\ref{rem:cart}). To our knowledge, the threshold is new for the graphs $C_n(1,a)$ with $a^2\equiv\pm1\pmod n$, that is, with $|H|=4$, such as $C_{10}(1,3)$, $C_{13}(1,5)$, $C_{15}(1,4)$ and $C_{17}(1,4)$, and for the twin-free graphs with no generator coprime to $n$ that are not Cartesian products, the smallest being $C_{12}(2,3)$, and the smallest with $H=\{\pm1\}$ being $C_{18}(2,3)$.}
\end{remark}

\section{\texorpdfstring{Automorphism groups and products}{Automorphism groups and products}}\label{sec:struct}

\begin{remark}[same automorphism group]\label{prop:group}
By Definitions~\ref{def:phi} and~\ref{def:theta}, $\theta(G)$ and $\Phi_k(G)$ depend only on $\Aut(G)$ as a permutation group of $V(G)$. By~\ref{cl:aut}, two twin-free graphs $C_n(i,j)$ and $C_n(i',j')$, both different from $C_{10}(1,3)$, with the same group $H$ have the same automorphism group, the group of maps $a\mapsto s+ha$ with $s\in\Z_n$ and $h\in H$. Hence they have the same $\theta$ and the same $\Phi_k$ for every $k$, whether or not they are isomorphic. For instance, $C_{12}(2,3)$ and $C_{12}(3,4)$, $C_{15}(1,4)$ and $C_{15}(3,5)$, and $C_{20}(2,5)$ and $C_{20}(4,5)$ are pairwise non-isomorphic, but each pair has the same $H$ (Table~\ref{tab:H4}).
\end{remark}

\begin{remark}[canonical double covers]\label{rem:dc}
Let $n\equiv2\pmod4$, let $i,j$ be odd and $j<n/2$. By the Chinese remainder theorem, $C_n(i,j)\cong C_{n/2}(i,j)\times K_2$ (indices modulo $n/2$), and $C_{n/2}(i,j)$ is a connected two-generator circulant graph of odd order, since $i\not\equiv\pm j\pmod{n/2}$. By~\ref{cl:twins}, the only such graph with twins is $K_5$, whose twins are adjacent, so $C_{n/2}(i,j)$ is vertex-determining. Fernandez and Hujdurovi\'c~\cite{FH} proved that every connected vertex-determining circulant $X$ of odd order is stable, that is, $\Aut(X\times K_2)\cong\Aut(X)\times\Z_2$. Hence $\Aut(C_n(i,j))\cong\Aut(C_{n/2}(i,j))\times\Z_2$; for instance, $C_{10}(1,3)\cong K_5\times K_2$ and $\Aut(C_{10}(1,3))\cong S_5\times\Z_2$ (Theorem~\ref{thm:twins}(5)).
\end{remark}

\begin{remark}[Cartesian products]\label{rem:cart}
If $p,q\ge3$ are coprime, then $C_{pq}(p,q)\cong C_p\,\square\,C_q$, by the Chinese remainder theorem (see also~\cite{Vil}). Thus $C_{12}(3,4)\cong C_3\,\square\,C_4$, $C_{15}(3,5)\cong C_3\,\square\,C_5$ and $C_{20}(4,5)\cong C_4\,\square\,C_5$ appear in Table~\ref{tab:H4}. The threshold of Cartesian products was computed in~\cite{AS-cart}, and Table~\ref{tab:H4} gives $\Phi_2$ and $\Phi_3$ for these tori. By~\cite[Theorem~4.1]{AS-cart}, $\theta(G_1\,\square\cdots\square\,G_k)=1+\max_i\,(\theta(G_i)-1)\,|V(G)|/|V(G_i)|$ when $G_1,\dots,G_k$ are pairwise non-isomorphic connected prime graphs, and Theorems~4.2--4.3 of~\cite{AS-cart} treat repeated factors; note that $C_4=K_2\,\square\,K_2$ is not prime. This gives $\theta=10$, $11$ and $16$ for the three tori above, in agreement with Theorem~\ref{thm:twinfree}(2) and Table~\ref{tab:H4}. Similarly, if $n\equiv2\pmod4$ and $\gcd(n,i)=2$, then $C_n(i,n/2)\cong C_{n/2}\,\square\,K_2$ by the Chinese remainder theorem, and~\cite[Theorem~4.1]{AS-cart} gives $\theta=n/2+2$, in agreement with Theorem~\ref{thm:twinfree}(1).
\end{remark}

\begin{remark}[tori]\label{rem:tori}
Let $C_n(i,j)$ be twin-free and different from $C_{10}(1,3)$, with $H=\{\pm1,\pm t\}$, $t^2\equiv1$, and $A=\Aut(C_n(i,j))=\Z_n\rtimes H$, and suppose that $n=UV$ with $\gcd(U,V)=1$, $t\equiv1\pmod U$ and $t\equiv-1\pmod V$. Then $U,V\ge3$, since otherwise $t\equiv\pm1\pmod n$. By the Chinese remainder theorem, $\Z_n\cong\Z_U\times\Z_V$, and $(s,h)\mapsto\bigl((s\bmod U,h\bmod U),(s\bmod V,h\bmod V)\bigr)$ is an injective homomorphism from $A$ into $D_U\times D_V$, where $D_U=\Z_U\rtimes\{\pm1\}$, compatible with the actions on $\Z_n$ and on $\Z_U\times\Z_V$; as both groups have order $4n$, it is an isomorphism of permutation groups. Now $D_U\times D_V$, acting on $\Z_U\times\Z_V$, is the automorphism group of the torus $C_U\,\square\,C_V$~\cite{HIK} (if $4\in\{U,V\}$, use $C_4=K_2\,\square\,K_2$). By Remark~\ref{prop:group}, $C_n(i,j)$ has the same $\theta$ and $\Phi_k$ as $C_U\,\square\,C_V$; in particular its threshold can also be obtained from~\cite[Theorem~4.1]{AS-cart}. Such $U,V$ exist if and only if $t\equiv\pm1\pmod{2^{v_2(n)}}$: the odd prime powers $p^f\,\|\,n$ satisfy $t\equiv\pm1\pmod{p^f}$, and one assigns each prime power to $U$ or to $V$ accordingly. They exist, for instance, for every odd $n$ ($U=g_-$, $V=g_+$). This explains the pairs of Table~\ref{tab:H4}, with $(U,V)=(4,3)$, $(3,5)$ and $(4,5)$. They do not exist for $C_{24}(1,5)$, since $5\not\equiv\pm1\pmod8$; for this graph Theorem~\ref{thm:H4}(b) gives $\Phi_2=171\,082$ and $\Phi_3=2\,940\,817\,338$.
\end{remark}

\section{\texorpdfstring{Circulant graphs with more generators}{Circulant graphs with more generators}}\label{sec:prime}
In this section the number of generators is arbitrary.

\subsection{\texorpdfstring{Prime order}{Prime order}}
{Let $p\ge5$ be a prime and $S\subseteq\Z_p^*$ with $S=-S$, $S\ne\emptyset$ and $S\ne\Z_p^*$. Then $C_p(S)$ is connected and it is neither $K_p$ nor its complement. By a theorem of Alspach~\cite{Als}, $\Aut(C_p(S))=\Z_p\rtimes H$, acting by $x\mapsto s+hx$, where $H=\Aut(\Z_p,S)=\{h\in\Z_p^*:hS=S\}$. As a subgroup of the cyclic group $\Z_p^*$, $H$ is cyclic, and its order ${\nu}=|H|$ is even since $-1\in H$.

\begin{theorem}[circulant graphs of prime order]\label{thm:prime}
With this notation, $\theta(C_p(S))=(p+3)/2$ and
\[
\Phi_k(C_p(S))=\frac1{p{\nu}}\Bigl(k^p-k+p\sum_{d\mid {\nu},\ d>1}\mu(d)\bigl(k^{1+(p-1)/d}-k\bigr)\Bigr).
\]
In particular, $\Phi_k(C_p(S))$ depends only on $p$ and ${\nu}$, and $\Phi_k(C_p(S))=\frac2{\nu}\Phi_k(C_p)$ when ${\nu}$ is a power of~$2$.
\end{theorem}

\begin{proof}
A translation $(s,1)$, $s\ne0$, is a $p$-cycle. Let $h\in H\setminus\{1\}$. Since $1-h$ is invertible, $x\mapsto s+hx$ has exactly one fixed point, and it is conjugate by a translation to $x\mapsto hx$, whose cycles on $\Z_p^*$ are the cosets of $\langle h\rangle$; so it has $1+(p-1)/\mathrm{ord}(h)$ cycles. This number is largest for $h=-1$, which gives $(p+1)/2$ cycles, and $\theta=(p+3)/2$ by Definition~\ref{def:theta}.

For $\Phi_k$ we apply Theorem~\ref{thm:general}, in which $m\in\{1,p\}$. The cyclic group $H$ has exactly one subgroup $L$ of each order $d\mid {\nu}$, and $\mu(1,L)=\mu(d)$. Let $L=\langle h\rangle$ with $d>1$. Since $h^d=1$, $h\ne1$ and $1-h$ is invertible, we have $1+h+\dots+h^{d-1}\equiv0$; hence every value $s=\sigma(h)$ defines a cocycle, and $|Z^1(L)|=p$. As $x\mapsto\delta_x$ is injective, $|B^1(L)|=p$, so $Z^1(L)=B^1(L)$ and there is a single class, represented by $\sigma=0$. For this representative, $L$ has one orbit on $\Z_1$ and $1+(p-1)/d$ orbits on $\Z_p$, namely $\{0\}$ and the cosets of $L$ in $\Z_p^*$. For $L=1$ the orbits are the points. Therefore the number of colorings with trivial stabilizer is
\[
(k^p-k)+p\sum_{d\mid {\nu},\ d>1}\mu(d)\bigl(k^{1+(p-1)/d}-k\bigr),
\]
and we divide by $|\Aut(C_p(S))|=p{\nu}$. If ${\nu}$ is a power of $2$, Corollary~\ref{cor:cyclic2} applies.
\end{proof}

Theorem~\ref{thm:prime} contains the prime-order cases of Theorems~\ref{thm:twinfree} and~\ref{thm:H4}: for $|S|=4$, that is, $C_p(1,a)$, we have ${\nu}=2$ if $a^2\not\equiv\pm1$ and ${\nu}=4$ if $a^2\equiv-1$, while $a^2\equiv1$ forces $a\equiv\pm1$.

\begin{corollary}[Paley graphs of prime order]\label{cor:paley}
Let $p\equiv1\pmod4$ be a prime, $p\ge5$, and let $P_p=C_p(Q)$ be the Paley graph, where $Q$ is the set of non-zero squares modulo $p$. Then $\theta(P_p)=(p+3)/2$ and
\[
\Phi_k(P_p)=\frac2{p(p-1)}\Bigl(k^p-k+p\sum_{d\mid\frac{p-1}2,\ d>1}\mu(d)\bigl(k^{1+(p-1)/d}-k\bigr)\Bigr).
\]
\end{corollary}

\begin{proof}
Since $p\equiv1\pmod4$, $-1\in Q$, so $Q=-Q$, and $Q\ne\Z_p^*$. A unit $h$ satisfies $hQ=Q$ if and only if $h$ is a square, so $H=Q$ and ${\nu}=(p-1)/2$. Apply Theorem~\ref{thm:prime}.
\end{proof}

For instance, $P_{13}=C_{13}(1,3,4)$ has ${\nu}=6$, $\Phi_2=80$ and $\Phi_3=20\,040$, and $P_{17}=C_{17}(1,2,4,8)$ has ${\nu}=8$, so that $\Phi_k(P_{17})=\frac14\Phi_k(C_{17})$, for instance $\Phi_2(P_{17})=3600/4=900$. For $P_5=C_5$ one recovers $\Phi_2=0$ and $\Dist(C_5)=3$.
}

\subsection{\texorpdfstring{Crown graphs}{Crown graphs}}
For $q\ge3$, the crown graph $K_q\times K_2$ is $K_{q,q}$ minus a perfect matching. Its vertices form $q$ pairs of co-twins $\{x_r,y_r\}$, $r\in[q]$, where $x_r$ is adjacent to $y_s$ if and only if $r\ne s$. Cockburn, Hatavets and Swartz showed that the vertex-transitive, twin-free, triangle-free graphs with co-twins are exactly the crown graphs~\cite[Proposition~24]{CHS}, and that, for $q$ odd, $K_q\times K_2\cong C_{2q}(1,3,\dots,q-2)$~\cite[Proposition~19]{CHS}; for instance, $K_3\times K_2=C_6$ and $K_5\times K_2\cong C_{10}(1,3)$. For odd $q\ge5$, $|\Aut(K_q\times K_2)|=2\,q!$ is larger than $2q\,|\Z_{2q}^*|<2q^2$, the order of the normalizer of the translation group of $C_{2q}(1,3,\dots,q-2)$ in the symmetric group of $\Z_{2q}$, so this translation group is not normal and Theorem~\ref{lem:compl} does not apply to it. A direct argument gives the following.

\begin{proposition}[crown graphs]\label{prop:crown}
Let $q\ge3$. Then $\Aut(K_q\times K_2)\cong S_q\times\Z_2$, $\theta(K_q\times K_2)=2q-1$, and
\[
\Phi_k(K_q\times K_2)=\frac12\biggl[\binom{k^2}{q}-\sum_{r=0}^{\lfloor q/2\rfloor}\binom{k}{q-2r}\binom{\binom k2}{r}\biggr].
\]
\end{proposition}

\begin{proof}
The complement of $K_q\times K_2$ is $K_q\,\square\,K_2$, and $K_q$ and $K_2$ are relatively prime, so $\Aut(K_q\times K_2)=\Aut(K_q)\times\Aut(K_2)\cong S_q\times\Z_2$~\cite{HIK} (see also~\cite[Corollary~23]{CHS}). Here $S_q$ permutes the pairs, $\pi\in S_q$ mapping $x_r$ to $x_{\pi(r)}$ and $y_r$ to $y_{\pi(r)}$, and the generator $\beta$ of $\Z_2$ exchanges $x_r$ and $y_r$ for every $r$. An element $\pi\in S_q$ has twice as many cycles on the vertices as on $[q]$, hence at most $2q-2$ cycles if $\pi\ne\mathrm{id}$, with equality for the transpositions. For $\beta\pi$, each cycle of $\pi$ of length $\lambda$ gives one cycle of length $2\lambda$ if $\lambda$ is odd and two cycles of length $\lambda$ if $\lambda$ is even, so $\beta\pi$ has at most $q<2q-2$ cycles. Hence $\theta=2q-1$ by Definition~\ref{def:theta}.

A coloring with colors in $[k]$ is the family of the $q$ ordered pairs $(c(x_r),c(y_r))\in[k]^2$. It is fixed by no non-identity element of $S_q$ if and only if these $q$ pairs are distinct, and then it is fixed by no element $\beta\pi$ if and only if the set $P$ of the pairs is not invariant under the reversal $(a,b)\mapsto(b,a)$. Two such colorings are equivalent if and only if their sets $P$ are equal or reversed. A reversal-invariant set of $q$ pairs consists of $q-2r$ diagonal pairs $(a,a)$ and $r$ couples $\{(a,b),(b,a)\}$ with $a\ne b$, $0\le r\le\lfloor q/2\rfloor$, which gives the formula.
\end{proof}

The least $k$ with $\Phi_k>0$ is $\Dist(K_q\times K_2)$, which was determined in~\cite[Proposition~25]{CHS}. For $q=3$, Proposition~\ref{prop:crown} gives back $\theta(C_6)=5$ and $\Phi_2(C_6)=1$, and for $q=5$ it gives Theorem~\ref{thm:twins}(5). For $q=7$, the graph $C_{14}(1,3,5)\cong K_7\times K_2$ has $\theta=13$, $\Phi_2=0$ and $\Phi_3=15$, so that $\Dist(C_{14}(1,3,5))=3$.

\section{\texorpdfstring{Powers of cycles}{Powers of cycles}}\label{sec:powers}
\begingroup

For $1\le r\le\lfloor n/2\rfloor$, the $r$-th power of the cycle $C_n$ is $C_n^r=C_n(1,2,\dots,r)$: two vertices are adjacent when their distance in $C_n$ is at most~$r$. Alikhani and Soltani~\cite{ASo2} (Theorem~2.15 of the arXiv version) state that, for $r\ge2$, $\Aut(C_n^r)=\Aut(C_n)$ when $n>2r$ and $\Aut(C_n^r)=\Aut(K_n)$ when $n\le2r$. The first assertion fails for $n=2r+1$ and for $n=2r+2$: in these two cases $C_n^r$ is $K_n$, or $K_n$ minus a perfect matching, and its automorphism group is much larger than $\Aut(C_n)$ (Figure~\ref{fig:powers}). Proposition~\ref{prop:powers} below gives the correct statement: the right condition is $n\ge2r+3$, and we prove it by counting common neighbors (Lemma~\ref{lem:powers}).

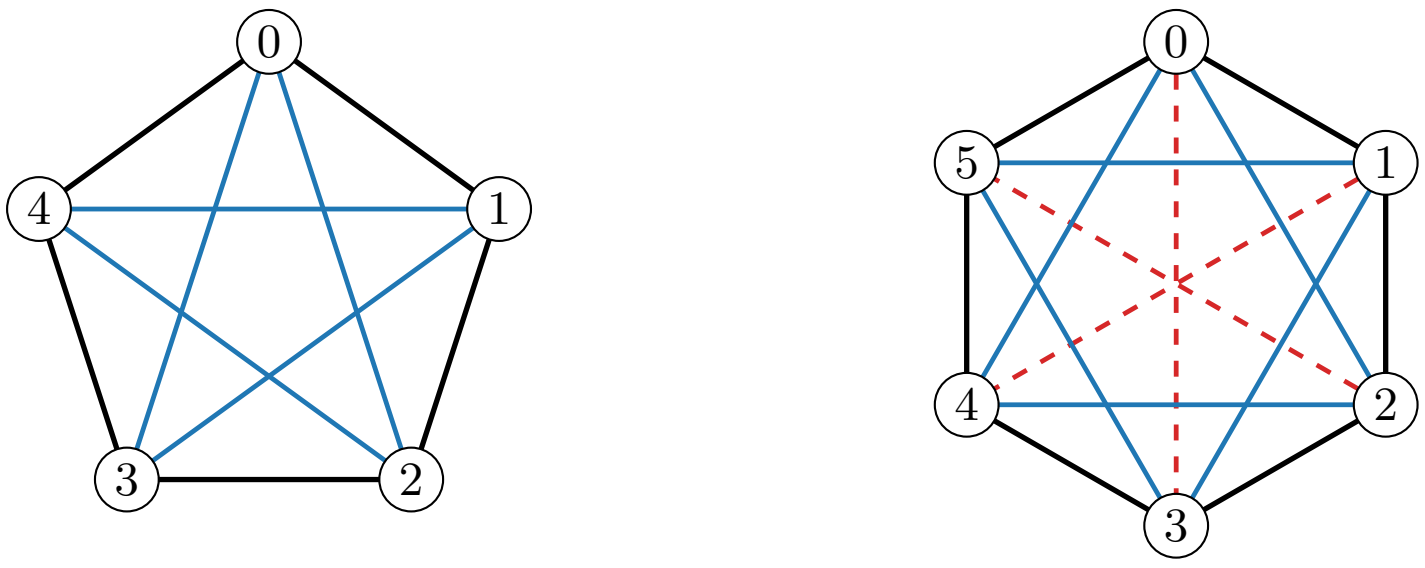
\begingroup\begin{figure}[ht]
\centering
\begin{tikzpicture}[v/.style={circle,draw,fill=white,inner sep=1pt,minimum size=12pt,font=\footnotesize},
  eA/.style={line width=1pt,color=dOne}, eB/.style={line width=0.9pt,color=dTwo},
  nm/.style={line width=0.9pt,color=dMiss,dashed}]
\begin{scope}
  \foreach \i in {0,...,4} \coordinate (a\i) at ({90-72*\i}:1.6);
  \foreach \i in {0,...,4} {\pgfmathtruncatemacro{\j}{mod(\i+2,5)} \draw[eB] (a\i)--(a\j);}
  \foreach \i in {0,...,4} {\pgfmathtruncatemacro{\j}{mod(\i+1,5)} \draw[eA] (a\i)--(a\j);}
  \foreach \i in {0,...,4} \node[v] at (a\i) {$\i$};
  \node at (0,-2.2) {$C_5^2=K_5$ \ ($n=2r+1$)};
\end{scope}
\begin{scope}[xshift=6cm]
  \foreach \i in {0,...,5} \coordinate (b\i) at ({90-60*\i}:1.6);
  \foreach \i in {0,...,2} {\pgfmathtruncatemacro{\j}{\i+3} \draw[nm] (b\i)--(b\j);}
  \foreach \i in {0,...,5} {\pgfmathtruncatemacro{\j}{mod(\i+2,6)} \draw[eB] (b\i)--(b\j);}
  \foreach \i in {0,...,5} {\pgfmathtruncatemacro{\j}{mod(\i+1,6)} \draw[eA] (b\i)--(b\j);}
  \foreach \i in {0,...,5} \node[v] at (b\i) {$\i$};
  \node at (0,-2.2) {$C_6^2=K_6-\{03,14,25\}$ \ ($n=2r+2$)};
\end{scope}
\end{tikzpicture}
\caption{The two exceptional cases for $r=2$. Edges between vertices at distance $1$ (black) and $2$ (blue) in $C_n$; the dashed pairs are the non-edges $\{a,a+n/2\}$. $\Aut(C_5^2)=S_5$ has order $120$ and $\Aut(C_6^2)\cong\Z_2\wr S_3$ has order $48$, whereas $|\Aut(C_5)|=10$ and $|\Aut(C_6)|=12$.}
\label{fig:powers}
\end{figure}
\endgroup

\begin{lemma}\label{lem:powers}
Let $r\ge1$ and $n\ge2r+3$. In $C_n^r$, two vertices at distance $d\in\{1,\dots,r\}$ in $C_n$ have exactly
\[
\lambda(d)=2r-1-d+\max\{0,\,d+2r+1-n\}
\]
common neighbors. In particular $\lambda(1)=2r-2$ and $\lambda(d)\le2r-3$ for $2\le d\le r$, and $\Aut(C_n^r)=\Z_n\rtimes\{\pm1\}=\Aut(C_n)$.
\end{lemma}

\begin{proof}
By vertex-transitivity we may take the vertices $0$ and $d$. Since $n\ge2r+1$, the closed neighborhoods are the arcs $A_0=\{-r,\dots,r\}$ and $A_d=\{d-r,\dots,d+r\}$, each with $2r+1$ elements. Write $x\in A_0$ as $x=s$ with $-r\le s\le r$; then $x\in A_d$ if and only if $s-d-t\in\{0,\pm n\}$ for some $t\in[-r,r]$, and such a $t$ is unique. The value $0$ occurs for $s\in[d-r,r]$ ($2r+1-d$ values), the value $-n$ for $s\in[-r,\,d-n+r]$ ($\max\{0,d+2r+1-n\}$ values), and the value $n$ never occurs because $s\le r<d+n-r$. The two intervals of $s$ are disjoint because $n>2r$. Removing $0$ and $d$, which lie in $A_0\cap A_d$, gives $\lambda(d)$. For $d=1$ the maximum vanishes since $n\ge2r+3$. For $2\le d\le r$, either the maximum vanishes and $\lambda(d)=2r-1-d\le2r-3$, or $\lambda(d)=4r-n\le2r-3$.

Hence the edges $\{a,a+1\}$ are exactly the edges of $C_n^r$ whose endpoints have $2r-2$ common neighbors. Every automorphism of $C_n^r$ therefore preserves the Hamiltonian cycle $(0,1,\dots,n-1)$ and lies in $\Aut(C_n)=\Z_n\rtimes\{\pm1\}$. Conversely, every element of $\Z_n\rtimes\{\pm1\}$ is an automorphism of $C_n^r$.
\end{proof}

\begingroup\begin{proposition}[automorphism group of $C_n^r$]\label{prop:powers}
Let $n\ge3$ and $1\le r\le\lfloor n/2\rfloor$.
\begin{enumerate}[label=\textup{(\alph*)}]
\item If $n\le2r+1$, then $C_n^r=K_n$ and $\Aut(C_n^r)=S_n$.
\item If $n=2r+2$, then $C_n^r=K_n-M$, where $M=\{\{a,a+n/2\}:a\in\Z_n\}$ is a perfect matching, and $\Aut(C_n^r)\cong\Z_2\wr S_{r+1}$, of order $2^{r+1}(r+1)!$.
\item If $n\ge2r+3$, then $\Aut(C_n^r)=\Z_n\rtimes\{\pm1\}=\Aut(C_n)$, of order $2n$.
\end{enumerate}
In particular, for $r\ge2$, $\Aut(C_n^r)\ne\Aut(C_n)$ when $n\in\{2r+1,2r+2\}$, so the hypothesis $n>2r$ in~\cite{ASo2} must be replaced by $n\ge2r+3$.
\end{proposition}

\begin{proof}
Two vertices of $C_n$ are at distance at most $\lfloor n/2\rfloor$ in $C_n$, and at distance exactly $n/2$ (for $n$ even) if and only if they are of the form $a,a+n/2$.

(a) If $n\le2r+1$, then $\lfloor n/2\rfloor\le r$, so any two vertices are adjacent.

(b) If $n=2r+2$, then $\lfloor n/2\rfloor=r+1$, so two vertices are nonadjacent if and only if they are at distance $r+1=n/2$, that is, if they form a pair of~$M$. A graph and its complement have the same automorphisms, and the complement of $K_n-M$ is the perfect matching $M$ with $r+1$ edges. Its automorphisms permute the $r+1$ edges and may exchange the two ends of each edge, so they form $\Z_2\wr S_{r+1}$.

(c) This is Lemma~\ref{lem:powers}.

Finally, for $r\ge2$ we have $|S_n|=n!>2n$ for $n=2r+1\ge5$, and $2^{r+1}(r+1)!>4(r+1)=2n$ for $n=2r+2\ge6$. (For $r=1$ there is no exception: $C_3=K_3$ and $C_4=K_4-M$, with $S_3=\Aut(C_3)$ and $\Z_2\wr S_2=\Aut(C_4)$.)
\end{proof}

The proof of~\cite[Theorem~2.15]{ASo2} shows that $\Aut(C_n^r)=\Aut(C_n^{r-1})$ for $n>2r$, by comparing sets of common neighbors, and then iterates. This step fails for $n=2r+1$ and for $n=2r+2$. For instance, for $n=2r+1$ and $r\ge2$, the complement of $C_n^{r-1}$ is $C_n(r)$, a Hamiltonian cycle since $\gcd(2r+1,r)=1$; hence $\Aut(C_n^{r-1})=\Aut(C_n)$, while $\Aut(C_n^r)=S_n$. For $n=2r+2$ and $r\ge2$, $\Aut(C_n^{r-1})=\Aut(C_n)$ by Lemma~\ref{lem:powers}, while $\Aut(C_n^r)\cong\Z_2\wr S_{r+1}$.
\endgroup

\begin{corollary}[powers of cycles]\label{cor:powers}
Let $n\ge3$ and $1\le r\le\lfloor n/2\rfloor$.
\begin{enumerate}[label=\textup{(\arabic*)}]
\item If $n\ge2r+3$, then $\Phi_k(C_n^r)=\Phi_k(C_n)$ for all $k$, given by~\eqref{eq:cycle}. Moreover, $\theta(C_n^r)=\lfloor n/2\rfloor+2$.
\item If $n=2r+2$, then $\Phi_k(C_n^r)=\binom{\binom k2}{r+1}$.
\item If $n\le2r+1$, then $\Phi_k(C_n^r)=\binom kn$.
\end{enumerate}
In~(2) and~(3), the graph has twins, so $\theta=n$~\cite[Lemma~3.1]{AAS}. In~(1), the value $\theta=\lfloor n/2\rfloor+2$ is due to~\cite{AAS} for $r=1$.
\end{corollary}

\begin{proof}
(1) By Proposition~\ref{prop:powers}(c), $\Aut(C_n^r)$ and $\Aut(C_n)$ are the same permutation group of $\Z_n$, so they have the same $\theta$ and $\Phi_k$ (Remark~\ref{prop:group}), and $\theta(C_n)=\lfloor n/2\rfloor+2$~\cite{AAS}. (2) By Proposition~\ref{prop:powers}(b), the only nonadjacent pairs are $\{a,a+n/2\}$, which are nonadjacent twins. Lemma~\ref{lem:twins} applies with $m=2$ and $\widehat G=K_{r+1}$, which gives the group and $\Phi_k=\Phi_{\binom k2}(K_{r+1})=\binom{\binom k2}{r+1}$. (3) By Proposition~\ref{prop:powers}(a), $C_n^r=K_n$.
\end{proof}

\begin{corollary}[distinguishing number of $C_n^r$]\label{cor:Dpowers}
{Let $n\ge3$ and $2\le r\le\lfloor n/2\rfloor$. Then $\Dist(C_n^r)=n$ if $n\le2r+1$, $\Dist(C_n^r)=\min\{q:\binom q2\ge r+1\}\ge3$ if $n=2r+2$, and $\Dist(C_n^r)=\Dist(C_n)=2$ if $n\ge2r+3$. In particular, the equality $\Dist(C_n^r)=\Dist(C_n)$ for $n>2r$, stated in~\cite[Corollary~2.16(i)]{ASo2} (arXiv version), fails for $n\in\{2r+1,2r+2\}$; for instance, $\Dist(C_6^2)=\Dist(K_{2,2,2})=3$, whereas $\Dist(C_6)=2$.}
\end{corollary}

\begin{proof}
{$\Dist(G)$ is the least $k$ with $\Phi_k(G)>0$, so the values follow from Corollary~\ref{cor:powers}, using $\binom22=1<r+1$ for $n=2r+2$, and $\Dist(C_m)=2$ for $m\ge6$~\cite{AC} for $n\ge2r+3\ge7$. Finally, $\Dist(C_n)\le3<n$ for $n=2r+1\ge5$, and $\Dist(C_n)=2<3$ for $n=2r+2\ge6$.}
\end{proof}

For instance, $\Phi_2(C_9^3)=14$, $\Phi_3(C_{10}^3)=2712$ and $\theta(C_{10}^3)=7$. We checked Lemma~\ref{lem:powers}, Proposition~\ref{prop:powers} and Corollary~\ref{cor:powers} by computer: the formula for $\lambda(d)$ for all $r\le11$, $n<2r+40$; the automorphism group and $\theta$ for all $224$ graphs $C_n^r$ with $n\le30$; and $\Phi_k$, $k\le4$, against exhaustive enumeration for ten graphs with $n\le11$.
\endgroup

\section{Subdivided circulant graphs, subdivided generator \texorpdfstring{$g<n/2$}{g<n/2}}\label{sec:sub}

Here $N=n(\ell+1)$ and $\Aut=\Z_n\rtimes H'$, with the action described in~\ref{cl:sub}.

\begin{theorem}\label{thm:sub}
Let $G=C_n(i^{\sub\ell},j)$ (subdivided generator $g=i$; here $j=n/2$ is allowed) or $G=C_n(i,j^{\sub\ell})$ with $j<n/2$ ($g=j$).
\begin{enumerate}[label=\textup{(\arabic*)}]
\item The threshold is $\theta(G)=1+(N+F)/2$, where
\[
F=\max_{h\in H'\setminus\{1\}}F_{h},\qquad
F_{h}=\begin{cases}(\ell+1)\gcd(n,h-1), & hg\equiv g,\\[2pt] \gcd(n,h-1)\bigl(1+\varepsilon\,[\gcd(n,h-1)\mid g]\bigr), & hg\equiv-g.\end{cases}
\]
In particular, if $H'=\{\pm1\}$, then $F=1+\varepsilon$ for $n$ odd, $F=2$ for $n$ even and $g$ odd, and $F=2+2\varepsilon$ for $n$ and $g$ even.
\item If $H'=\{\pm1\}$, then
\[
\Phi_k(G)=\frac1{4n}\sum_{d\mid n}\mu(d)\Bigl(2k^{N/d}-n\,R'_d(k)\Bigr),
\]
where, with $Q=N/(2d)$,
\[
R'_d(k)=\begin{cases}
2k^{(N/d+1+\varepsilon)/2}, & n/d \text{ odd},\\
k^{Q+1}+k^{Q+\varepsilon}, & n/d\text{ even},\ g\text{ odd},\\
k^{Q+1+\varepsilon}+k^{Q}, & n/d\text{ even},\ g\text{ even}.
\end{cases}
\]
\item If $H'=\{\pm1,\pm\tau\}$ ($\tau g\equiv g$, $\tau^2\equiv1$), then $\Phi_k$ is given in closed form by Theorem~\ref{thm:H4sub}.
\end{enumerate}
By~\ref{cl:dist}, $\Dist(G)=2$, and the number of non-equivalent $2$-distinguishing colorings is $\varphi_2(G)=\Phi_2(G)$ (this identity holds for every graph with a non-trivial automorphism, since then $\Phi_1=0$).
\end{theorem}

\begin{proof}
\begingroup(1) Every $h\in H'$ preserves $\{\pm i\}$ and $\{\pm j\}$, so $h^2$ fixes $i$ and $j$, and $h^2\equiv1$ by~\ref{cl:H}. Let $h\in H'\setminus\{1\}$ and $\gamma_h=\gcd(n,h-1)$. The base vertices fixed by $(s,h)$ are the $u_a$ with $(1-h)a\equiv s$; there are $0$ or $\gamma_h$ of them, and $\gamma_h$ for $s=0$.
\begin{itemize}[leftmargin=1.5em]
\item If $hg\equiv g$, a path $P_a$ is mapped onto itself only if $u_a$ is fixed, and then it is fixed pointwise. Hence $f((s,h))\in\{0,(\ell+1)\gamma_h\}$.
\item If $hg\equiv-g$, the path $P_a$ is mapped onto itself, reversed, if and only if $(1-h)a\equiv s-g$, and it then contributes its middle vertex when $\ell$ is odd. Both congruences have solutions only if $\gamma_h$ divides $s$ and $s-g$, hence $g$. Therefore $f((s,h))\le\gamma_h\bigl(1+\varepsilon[\gamma_h\mid g]\bigr)$.
\end{itemize}
In both cases the maximum $F_h$ of $f((s,h))$ over $s$ is attained at $s=0$, and $(0,h)$ is an involution. Since $c(\sigma)\le(N+f(\sigma))/2$, with equality if and only if $\sigma$ is an involution, the maximum of $c$ over the elements $(s,h)$ with $h\ne1$ is $(N+F)/2$. A translation $(s,1)$, $s\ne0$, has $(\ell+1)\gcd(n,s)\le N/2$ cycles, and $F\ge F_{-1}\ge1$. This proves~(1); the values for $H'=\{\pm1\}$ are those of $F_{-1}$.

(2) Here $\Aut$ is the dihedral group $\Z_n\rtimes\{\pm1\}$, and we apply Lemma~\ref{lem:mobius}. The rotation group $T_d$ acts freely on $V(G)$, so it has $N/d$ orbits, and $\mu(1,T_d)=\mu(d)$. Let ${\Delta}$ be one of the $n/d$ dihedral subgroups of order $2d$; its reflections are the $(s,-1)$ with $s$ in a fixed class $s_0$ modulo $n/d$. By Burnside's lemma, ${\Delta}$ has $(N/d+\bar f)/2$ orbits, where $\bar f$ is the average number of fixed vertices of its $d$ reflections. By the proof of~(1), $(s,-1)$ fixes $\#\{a:2a\equiv s\}+\varepsilon\,\#\{a:2a\equiv s-g\}$ vertices.
\begin{itemize}[leftmargin=1.5em]
\item If $n/d$ is odd, then $\bar f=1+\varepsilon$: for $n$ odd, each count equals~$1$; for $n$ even, half of the $d$ values of $s$ are even and half are odd, and an even $s$ gives $2+2\varepsilon[g\text{ even}]$ fixed vertices, an odd $s$ gives $2\varepsilon[g\text{ odd}]$.
\item If $n/d$ is even, all $s$ in ${\Delta}$ have the parity of $s_0$, and half of the $n/d$ subgroups have $s_0$ even. For $g$ odd, $\bar f=2$ if $s_0$ is even and $\bar f=2\varepsilon$ if $s_0$ is odd; for $g$ even, $\bar f=2+2\varepsilon$ and $\bar f=0$ respectively.
\end{itemize}
With $Q=N/(2d)$, the $n/d$ subgroups ${\Delta}$, each with $\mu(1,{\Delta})=-d\mu(d)$, contribute $-d\mu(d)\cdot\frac nd\cdot\frac12R'_d(k)=-\frac n2\,\mu(d)\,R'_d(k)$ in total, which gives the formula.
\endgroup
\end{proof}

\begin{theorem}[closed formula for $|H'|=4$]\label{thm:H4sub}
Let $G$ be as in Theorem~\ref{thm:sub}, with $H'=\{\pm1,\pm\tau\}$, $\tau g\equiv g$ and $\tau^2\equiv1$. For $m\mid n$ and $h\in H'$, let $\gamma=\gcd(m,1-h)$ and
\[
F_m(s,h)=\begin{cases}(\ell+1)\,\gamma\,[\gamma\mid s], & hg\equiv g,\\ \gamma\bigl([\gamma\mid s]+\varepsilon\,[\gamma\mid s-g]\bigr), & hg\equiv-g.\end{cases}
\]
Then $\Phi_k(G)=\frac1{4n}\sum_{m\mid n}\mu(n/m)\,B'_m(k)$, where
\begin{multline*}
B'_m(k)=k^{(\ell+1)m}-\sum_{h\in\{-1,\tau,-\tau\}}c_{\{1,h\}}\sum_{s\in R_{\{1,h\}}}k^{\frac{(\ell+1)m+F_m(s,h)}2}\\
+2c_{H'}\sum_{(a,b)\in R_{H'}}k^{\frac{(\ell+1)m+F_m(a,-1)+F_m(b,\tau)+F_m(a-b,-\tau)}4},
\end{multline*}
and the representatives $R_L$ and the class sizes $c_L$ are given by Table~\ref{tab:classes} with $t=\tau$.
\end{theorem}

\begin{proof}
By~\ref{cl:sub}, $\Aut(G)=\Z_n\rtimes H'$, and the translations act freely on $V(G)$. We apply Theorem~\ref{lem:compl}: $V(G)/T_{n/m}$ consists of the classes of the base vertices $u_a$ and of the subdivision vertices $v_a^r$, $a\in\Z_m$, $1\le r\le\ell$, so it has $(\ell+1)m$ elements, and $(s,h)$ acts on it as in~\ref{cl:sub}, with indices modulo~$m$. The class of $u_a$ is fixed if and only if $(1-h)a\equiv s\pmod m$. If $hg\equiv g$, the class of $v_a^r$ is fixed if and only if that of $u_a$ is. If $hg\equiv-g$, the class of $v_a^r$ is mapped to that of $v_{s+ha-g}^{\ell+1-r}$, so it is fixed if and only if $(1-h)a\equiv s-g\pmod m$ and $r=(\ell+1)/2$. Hence $(s,h)$ has $F_m(s,h)$ fixed points on $V(G)/T_{n/m}$. Theorem~\ref{thm:general} and Lemma~\ref{lem:classes} apply to $\Z_n\rtimes H'$ with $t=\tau$, and the rest of the proof is that of Theorem~\ref{thm:H4}(b). Note that $\tau g\equiv g$, while $(-1)g\equiv-g$ and $(-\tau)g\equiv-g$.
\end{proof}

Applied to the group $\Z_n\rtimes\{\pm1\}$ (that is, to $C_n$ and to the subdivisions with $H'=\{\pm1\}$), the same computation, in which only the trivial group and the classes over $\{1,-1\}$ occur, gives back formula~\eqref{eq:cycle} and Theorem~\ref{thm:sub}(2).

\section{Subdivided circulant graphs \texorpdfstring{$C_{2j}(i,j^{\sub\ell})$}{C2j(i,j:l)}, \texorpdfstring{$j=n/2$}{j=n/2}}\label{sec:half}

Here $N=2j(\ell+1)$, the two paths between $u_a$ and $u_{a+j}$ being $P_a$ and $P_{a+j}$ (Section~\ref{sec:setting}), and $\Aut=B\rtimes(\Z_{2j}\rtimes\{\pm1\})$, $B\cong\Z_2^{\,j}$, of order $2^j\cdot4j$~\cite[Theorem~26]{CL}. Theorem~\ref{lem:compl} does not apply directly: the translation group is not normal in $\Aut$, since, for the translation ${\kappa}=(1,1)\in D$, the automorphism $\beta_a{\kappa}\beta_a$ agrees with ${\kappa}$ on the base vertices, which $\beta_a$ fixes, but maps $v_a^r$ to $v_{a+j+1}^{\ell+1-r}\ne v_{a+1}^r={\kappa}(v_a^r)$; as a translation is determined by its action on the base vertices, $\beta_a{\kappa}\beta_a$ is not a translation. We use instead a reduction to labelings.

\begin{theorem}\label{thm:half}
Let $j\ge2$, $W=k^\ell$, $W_{\mathrm p}=k^{\lceil\ell/2\rceil}$, and
\[
L_0=\binom W2,\qquad L_1=\binom{W_{\mathrm p}}2+\frac{W-W_{\mathrm p}}2.
\]
\begin{enumerate}[label=\textup{(\arabic*)}]
\item $\theta(C_{2j}(i,j^{\sub\ell}))=N-\ell+1=2j(\ell+1)-\ell+1$. For $\ell=1$ this equals $N$, since the graph has twins.
\item $\Phi_k(C_{2j}(i,j^{\sub\ell}))=\dfrac1{4j}\displaystyle\sum_{e\mid 2j}\mu(e)\Bigl(X_e-e\sum_{s=0}^{m-1}Y_{e,s}\Bigr)$, with $m=2j/e$ and:
\begin{itemize}[leftmargin=1.5em]
\item $X_e=k^mL_1^{\,m}$ if $e$ is even, and $X_e=k^mL_0^{\,m/2}$ if $e$ is odd;
\item $Y_{e,s}=k^{o}L_1^{\,o}$ if $e$ is even, and $Y_{e,s}=k^{o}L_0^{(o-q)/2}L_1^{\,q}$ if $e$ is odd;
\item here $o=(m+f_s)/2$, where $f_s=1$ if $m$ is odd, $f_s=2$ if $m$ and $s$ are even, and $f_s=0$ if $m$ is even and $s$ odd;
\item and $q=1$ if $s\equiv m/2\pmod 2$, $q=0$ otherwise.
\end{itemize}
\end{enumerate}
The formula does not depend on $i$.
\end{theorem}

\begin{proof}
\begingroup(1) Write the elements of $\Aut$ as $\beta\circ(s,h)$, by~\ref{cl:half}. The flip $\beta_a$ exchanges the $2\ell$ interior vertices of the two paths between $u_a$ and $u_{a+j}$ and fixes all other vertices, so $c(\beta_a)=N-\ell$. Let $\sigma\ne\mathrm{id}$, let $\mathrm{mov}(\sigma)$ be the set of vertices it moves, so that $c(\sigma)\le N-|\mathrm{mov}(\sigma)|/2$, and let $\omega\colon a\mapsto s+ha$ be the permutation it induces on the base vertices (the vertices of degree~$4$). Since $hj\equiv j$, $\omega$ permutes the pairs $\{a,a+j\}$. We show that $|\mathrm{mov}(\sigma)|\ge2\ell$.
\begin{itemize}[leftmargin=1.5em]
\item If $\omega=\mathrm{id}$, then $(s,h)=(0,1)$, because $D$ acts faithfully on the $2j\ge4$ base vertices, so $\sigma\in B\setminus\{\mathrm{id}\}$ exchanges the two paths of some pair, and $|\mathrm{mov}(\sigma)|\ge2\ell$.
\item If $\omega$ maps some pair $\{a,a+j\}$ onto another pair, then $u_a$ and the $2\ell$ interior vertices of the two paths between $u_a$ and $u_{a+j}$ are moved, so $|\mathrm{mov}(\sigma)|\ge2\ell+1$.
\item Otherwise $\omega\ne\mathrm{id}$ preserves every pair. If $\omega$ is a rotation, it is $a\mapsto a+j$: all $2j$ base vertices are moved, and each path between $u_a$ and $u_{a+j}$ is mapped onto itself reversed or onto the other path, so at most two interior vertices per pair are fixed; thus $|\mathrm{mov}(\sigma)|\ge2j+j(2\ell-2)\ge2\ell$. If $\omega$ is a reflection $a\mapsto s-a$, then $2a\in\{s,s-j\}$ for every $a$; since $2a$ takes $j$ distinct values, $j=2$. Then $\omega$ exchanges the two vertices of one pair and fixes the other pair pointwise, and at least $2\ell-2$ interior vertices of the exchanged pair are moved; thus $|\mathrm{mov}(\sigma)|\ge2\ell$.
\end{itemize}
Hence $c(\sigma)\le N-\ell$ for every $\sigma\ne\mathrm{id}$, with equality for $\beta_a$, and $\theta=N-\ell+1$ by Definition~\ref{def:theta}.

(2) Let $P_a=(u_a,v_a^1,\dots,v_a^\ell,u_{a+j})$; the two paths between $u_a$ and $u_{a+j}$ are $P_a$ and $P_{a+j}$. For a coloring $c$, let $w_a=(c(v_a^1),\dots,c(v_a^\ell))$, let $\overline w$ denote the reversal of a word $w$, and let $\Lambda_a=\{w_a,\overline{w_{a+j}}\}$ be the pair of words read from $u_a$; thus $\Lambda_{a+j}=\overline{\Lambda_a}$. By~\ref{cl:half}, $\beta_a$ replaces $(w_a,w_{a+j})$ by $(\overline{w_{a+j}},\overline{w_a})$, so it does not change $\Lambda_a$. An element ${\xi}=(s,h)\in D$ maps $v_a^r$ to $v_{s+ha}^r$, and $s+h(a+j)=(s+ha)+j$, so the coloring $c\circ{\xi}^{-1}$ has, at $s+ha$, the color of $u_a$ and the pair $\Lambda_a$, without reversal. Thus $D$ acts on the \emph{labelings} $L(c)=(c(u_a),\Lambda_a)_{a\in\Z_{2j}}$ by permuting the indices.

We claim that $c$ is distinguishing if and only if (i) every $\Lambda_a$ consists of two distinct words and (ii) $L(c)$ has trivial stabilizer in $D$. Indeed, $\beta_a$ fixes $c$ if and only if the two words of $\Lambda_a$ are equal. Under~(i), $B$ acts freely on the colorings with labeling $L(c)$, and these colorings form a single $B$-orbit. If ${\xi}\in D\setminus\{1\}$ fixes $L(c)$, then $c\circ{\xi}^{-1}$ and $c$ have the same labeling, so $c\circ{\xi}^{-1}=c\circ b^{-1}$ for some $b\in B$, and $b^{-1}{\xi}\ne\mathrm{id}$ fixes $c$. Conversely, if $b{\xi}$ fixes $c$ with ${\xi}\ne1$, then ${\xi}$ fixes $L(c)$. Moreover, since $B$ does not change labelings, every labeling satisfying~(i) comes from exactly $|B|$ colorings, and two distinguishing colorings are equivalent if and only if their labelings lie in the same $D$-orbit. Hence $\Phi_k$ is the number of $D$-orbits of labelings satisfying~(i) with trivial stabilizer in $D$, where such a labeling is a color $c(u_a)$ for every $a$ and an unordered pair $\Lambda_a$ of distinct words for every $a$, subject to $\Lambda_{a+j}=\overline{\Lambda_a}$.

We apply Lemma~\ref{lem:mobius} to $D$ acting on these labelings. A subgroup $K$ fixes a labeling if and only if the labeling is constant on the $K$-orbits of $\Z_{2j}$. The rotation by $j$ is central in $D$, so it permutes the $K$-orbits, as an involution. On an orbit $O$ with $O+j=O$, the label must equal its reversal: there are $L_1$ such pairs (two distinct palindromes, or a non-palindrome and its reversal). On a pair of orbits $\{O,O+j\}$, the label of $O$ is free ($L_0$ choices) and determines that of $O+j$. This gives the formula, the cases $e$ even and $e$ odd corresponding to $+j\in K$ and $+j\notin K$. For $e$ odd, $m=2j/e$ is even, the rotation by $j$ acts on $\Z_{2j}/T_e\cong\Z_m$ as $x\mapsto x+m/2$, and $o-q$ is even because the non-fixed orbits are exchanged in pairs.
\endgroup
\end{proof}

\Needspace{0.55\textheight}
\section{Summary and tables}\label{sec:tables}
Table~\ref{tab:summary} summarizes the results. Table~\ref{tab:dihedral} gives $\Phi_2$ for the twin-free graphs $C_n(i,j)$ with $H=\{\pm1\}$, Table~\ref{tab:H4} lists the twin-free graphs with $|H|=4$ and $n\le20$, and Table~\ref{tab:sub} gives values for subdivided graphs.

\begin{table}[!h]
\centering\small
\begin{tabular}{@{}l c c c c@{}}
\toprule
Graph & $N$ & $|\Aut|$ & $\theta$ & $\Phi_k$ \\
\midrule
$C_n(1,2)=K_n$, $n\in\{4,5\}$ & $n$ & $n!$ & $n$$^\dagger$ & $\binom kn$\\
$C_6(1,3)=K_{3,3}$ & $6$ & $72$ & $6$$^\dagger$ & $\binom{\binom k3}2$\\
$C_8(1,3)=K_{4,4}$ & $8$ & $1152$ & $8$$^\dagger$ & $\binom{\binom k4}2$\\
$i+j=n/2$, $n\neq8$ & $n$ & $2^{n/2}n$ & $n$$^\dagger$ & $\Phi_{\binom k2}(C_{n/2})$, eq.~\eqref{eq:cycle}\\
$C_{2q}(1,3,\dots,q-2)$, $q\ge5$ odd & $2q$ & $2\,q!$ & $2q-1$ & Prop.~\ref{prop:crown}\\
twin-free, $H=\{\pm1\}$ & $n$ & $2n$ & $\lfloor n/2\rfloor+2$$^\ddagger$ & $\Phi_k(C_n)$, eq.~\eqref{eq:cycle}\\
$C_n^r=C_n(1,\dots,r)$, $n\ge2r+3$ & $n$ & $2n$ & $\lfloor n/2\rfloor+2$$^\S$ & $\Phi_k(C_n)$, eq.~\eqref{eq:cycle}\\
$C_n^r$, $n=2r+2$ & $n$ & $2^{r+1}(r+1)!$ & $n^\dagger$ & $\binom{\binom k2}{r+1}$\\
twin-free, $H=\{\pm1,\pm t\}$, $t^2\equiv1$ & $n$ & $4n$ & $1+\frac{n+\max\gcd(n,t\mp1)}2$ & Thm.~\ref{thm:H4}(b)\\
twin-free, $H=\{\pm1,\pm t\}$, $t^2\equiv-1$ & $n$ & $4n$ & $\lfloor n/2\rfloor+2$ & $\frac12\Phi_k(C_n)$\\
subdivided, $g<\frac n2$, $H'=\{\pm1\}$ & $n(\ell+1)$ & $2n$ & $1+\frac{N+F}2$ & Thm.~\ref{thm:sub}(2)\\
same, $H'=\{\pm1,\pm\tau\}$ & $n(\ell+1)$ & $4n$ & $1+\frac{N+F}2$ & Thm.~\ref{thm:H4sub}\\
$C_{2j}(i,j^{\sub\ell})$ & $2j(\ell+1)$ & $2^j\,4j$ & $N-\ell+1$ & Thm.~\ref{thm:half}(2)\\
$C_p(S)$, $p$ prime, $\emptyset\ne S\ne\Z_p^*$ & $p$ & $p\nu$ & $\frac{p+3}2$ & Thm.~\ref{thm:prime}\\
\bottomrule
\end{tabular}
\caption{Distinguishing threshold and number of non-equivalent distinguishing colorings with at most $k$ colors. In every case $\varphi_{\Dist(G)}=\Phi_{\Dist(G)}$, and $\varphi_k=k!\,S(N,k)/|\Aut|$ for $k\ge\theta$. Values of $\theta$ listed for completeness: $^\dagger$~graphs with twins, $\theta=N$~\cite[Lemma~3.1]{AAS}; $^\ddagger$~also follows from~\cite{AS-cart} for the prisms $C_n(i,n/2)$, $\gcd(n,i)=2$ (Remark~\ref{rem:earlier}); $^\S$~due to~\cite{AAS} for $r=1$. In the last row, $\nu=|\Aut(\Z_p,S)|$. To our knowledge, for $|H|=4$, $\theta$ is new except for the tori $C_{pq}(p,q)\cong C_p\,\square\,C_q$, for which it also follows from~\cite{AS-cart}.}
\label{tab:summary}
\end{table}

\begin{table}[ht]
\centering\small
\begin{tabular}{@{}c|ccccccccccc@{}}
\toprule
$n$ & 6&7&8&9&10&11&12&13&14&15&16\\\midrule
$\varphi_2=\Phi_2$ & 1&2&6&14&30&62&127&252&493&968&1860\\
\bottomrule
\end{tabular}
\caption{Twin-free $C_n(i,j)$ with $H=\{\pm1\}$ (and $C_n$ itself):  number of non-equivalent $2$-distinguishing colorings. For instance $\varphi_2(C_6)=1$, which agrees with the cost $\rho=3$ of~\cite{CL}.}
\label{tab:dihedral}
\end{table}

\begin{table}[ht]
\centering\small
\begin{tabular}{@{}c l l c r r@{}}
\toprule
$n$ & $H$ & Graphs (up to isomorphism) & $\theta$ & $\varphi_2=\Phi_2$ & $\Phi_3$\\\midrule
$12$ & $\{\pm1,\pm5\}$ & $C_{12}(2,3)$;\ $C_{12}(3,4)\cong C_3\,\square\,C_4$ & $10$ & $44$ & $9\,667$\\
$13$ & $\{\pm1,\pm5\}$, $5^2\equiv-1$ & $C_{13}(1,5)$ & $8$ & $126$ & $30\,114$\\
$15$ & $\{\pm1,\pm4\}$, $4^2\equiv1$ & $C_{15}(1,4)$;\ $C_{15}(3,5)\cong C_3\,\square\,C_5$ & $11$ & $420$ & $233\,284$\\
$17$ & $\{\pm1,\pm4\}$, $4^2\equiv-1$ & $C_{17}(1,4)$ & $10$ & $1\,800$ & $1\,894\,200$\\
$20$ & $\{\pm1,\pm9\}$ & $C_{20}(2,5)$;\ $C_{20}(4,5)\cong C_4\,\square\,C_5$ & $16$ & $11\,772$ & $43\,165\,560$\\
\bottomrule
\end{tabular}
\caption{All twin-free $C_n(i,j)$ (twins in the sense of Section~\ref{sec:setting}) with $|H|=4$ and $n\le20$, other than $C_{10}(1,3)$ (Theorem~\ref{thm:twins}(5)), up to isomorphism. The two graphs in a row are not isomorphic, but they have the same automorphism group, hence the same invariants (Remark~\ref{prop:group}). For the tori, $\theta$ also follows from~\cite{AS-cart} (Remark~\ref{rem:cart}). The values of $\Phi_2$ and $\Phi_3$ are those of Theorem~\ref{thm:H4}; for $n=13$ and $n=17$, $\Phi_k=\frac12\Phi_k(C_n)$. The pairs in the rows $n=12,15,20$ are explained by Remark~\ref{rem:tori}.}
\label{tab:H4}
\end{table}

\begin{table}[ht]
\centering\small
\begin{tabular}{@{}lcccc@{\qquad}lcccc@{}}
\toprule
\multicolumn{5}{c}{$C_n(1^{\sub\ell},2)$, $H'=\{\pm1\}$} & \multicolumn{5}{c}{$C_{2j}(i,j^{\sub\ell})$}\\
\cmidrule(r){1-5}\cmidrule(l){6-10}
$n$ & $\ell$ & $N$ & $\theta$ & $\varphi_2$ & $j$ & $\ell$ & $N$ & $\theta$ & $\varphi_{\Dist}$\\\midrule
6 & 1 & 12 & 8 & 281 & 2 & 1 & 8 & 8 & $\varphi_3=36$\\
6 & 2 & 18 & 11 & 21\,434 & 2 & 2 & 12 & 11 & 45\\
7 & 1 & 14 & 9 & 1\,044 & 3 & 1 & 12 & 12 & 1\\
7 & 2 & 21 & 12 & 148\,774 & 3 & 2 & 18 & 17 & 990\\
8 & 1 & 16 & 10 & 3\,840 & 4 & 1 & 16 & 16 & 6\\
8 & 2 & 24 & 14 & 1\,045\,296 & 4 & 2 & 24 & 23 & 20\,020\\
9 & 1 & 18 & 11 & 14\,056 & 5 & 1 & 20 & 20 & 30\\
9 & 2 & 27 & 15 & 7\,448\,336 & 5 & 2 & 30 & 29 & 394\,084\\
\bottomrule
\end{tabular}
\caption{Subdivided graphs. On the right, $\Dist=3$ for $(j,\ell)=(2,1)$ and $\Dist=2$ otherwise.}
\label{tab:sub}
\end{table}

\FloatBarrier
\section{Computational verification}\label{sec:comp}

All automorphism groups were recomputed independently, with a VF2 isomorphism routine and with nauty~\cite{nauty}, and compared with the groups given in~\cite{CL} and~\cite{Als}. The thresholds were computed by maximizing the number of cycles over all non-identity automorphisms, and the numbers $\Phi_k$ by M\"obius inversion on the full subgroup lattice and, for small graphs, by exhaustive enumeration of all colorings. The following agreed with the results above in every case.
\begin{itemize}[leftmargin=1.5em]
\item \emph{Two-generator circulant graphs:} all $1\,470$ connected graphs $C_n(i,j)$ with $n\le36$ and without nonadjacent twins, including $j=n/2$ (the only exceptions to $\Aut=\Z_n\rtimes H$ are $K_4$, $K_5$ and $C_{10}(1,3)$, as predicted by~\ref{cl:twins} and~\ref{cl:aut}); $\theta$ and $\Phi_2,\Phi_3,\Phi_4$ for all twin-free graphs with $n\le20$, the twin cases for $n\le14$ and $C_{10}(1,3)$; the list of Table~\ref{tab:H4}, up to isomorphism.
\item \emph{Section~\ref{sec:H4}:} Theorem~\ref{thm:general} and Corollary~\ref{cor:cyclic2} for every $n\le24$ and every subgroup $H\ni-1$ of $\Z_n^*$, $k\le3$ ($108$ checks, $56$ of them with $H$ a cyclic $2$-group); Theorem~\ref{thm:H4} for all $523$ twin-free graphs $C_n(i,j)$ with $|H|=4$, $n\le72$, other than $C_{10}(1,3)$, $k\le5$, against a direct summation over $\mathcal P$, the full subgroup lattice ($n\le36$) and exhaustive enumeration ($k^n\le2\cdot10^7$).
\item \emph{Prime order:} all $2\,910$ graphs $C_p(S)$ with $5\le p\le23$ and $\emptyset\ne S\ne\Z_p^*$ ($|\Aut|=p\nu$); $\theta=(p+3)/2$ for all of them when $p\le13$ and for three graphs of each order $p\ge17$; $\Phi_2$ and $\Phi_3$ in $209$ cases, against exhaustive enumeration or the subgroup lattice.
\item \emph{Co-twins and crown graphs:} among the connected graphs $C_n(i,j)$ with $n\le40$ (co-twins force $n\in\{8,10\}$), only $C_{10}(1,2)$, $C_{10}(3,4)\cong C_{10}(1,2)$ and $C_{10}(1,3)$ have co-twins, and $|\Aut(C_{10}(1,2))|=20$; for $3\le q\le7$, $|\Aut(K_q\times K_2)|=2\,q!$, $\theta=2q-1$, and $\Phi_2$, $\Phi_3$ (and $\Phi_4$ for $q\le4$) against exhaustive enumeration; $C_{2q}(1,3,\dots,q-2)\cong K_q\times K_2$ for odd $q\le15$; and the values of $\Dist(K_q\times K_2)$ given by Proposition~\ref{prop:crown} agree with~\cite[Proposition~25]{CHS} for $q<40$.
\item \emph{Powers of cycles:} the checks described after Corollary~\ref{cor:Dpowers}, and $\Dist(C_n^r)$ for $n\le14$ (up to $n=10$ when $n=2r+2$).
\item \emph{Subdivisions:} all $390$ graphs with $j<n/2$, $n\le14$, $\ell\le3$, and all $60$ graphs $C_n(i^{\sub\ell},n/2)$, $n\le16$, $\ell\le3$ ($|\Aut|$, $\theta$, and $\Phi_2,\Phi_3$ against Theorem~\ref{thm:sub}(2)); Theorem~\ref{thm:H4sub} for all $162$ subdivisions with $|H'|=4$, $n\le30$, $\ell\le3$, $k\le3$ (full subgroup lattice for $n\le20$, $\ell\le2$); the graphs $C_{2j}(i,j^{\sub\ell})$ with $j\le6$, $\ell\le3$ ($|\Aut|=2^j\cdot4j$ and $\theta$), and Theorem~\ref{thm:half} against the orbit computation for $j\le8$, $\ell\le4$, $k\le5$, and against exhaustive enumeration when $k^N\le3\cdot10^6$.
\end{itemize}

\paragraph{Data availability.} The Python and C scripts used for these computations, with a description of each check, are available as ancillary files with the arXiv version of this article.

\section{\texorpdfstring{Conclusion and Perspectives}{Conclusion and Perspectives}}\label{sec:concl}
The main result of this paper, Theorem~\ref{lem:compl}, reduces the M\"obius inversion that counts distinguishing colorings to the subgroups that meet a cyclic normal subgroup trivially. For circulant graphs whose translation group is normal, these subgroups are described by $1$-cocycles (Theorem~\ref{thm:general}), and the resulting formula becomes explicit when $H$ is a cyclic $2$-group or has order~$4$. As applications, we have determined $\theta$, $\Phi_k$ and $\varphi_k$ in closed form for every connected two-generator circulant graph $C_n(i,j)$, for its subdivisions, including the graphs $C_{2j}(i,j^{\sub\ell})$, for the powers of cycles, for all circulant graphs of prime order (with any number of generators, the Paley graphs included) and for the crown graphs (Table~\ref{tab:summary}). We have also shown that, for twin-free two-generator circulant graphs other than $C_{10}(1,3)$, these invariants depend only on $n$ and $H$, and that many of these graphs have the same automorphism group as a torus $C_U\,\square\,C_V$. Finally, we have improved the description of $\Aut(C_n^r)$ and of $\Dist(C_n^r)$ given in~\cite{ASo2} for $n\in\{2r+1,2r+2\}$, and we have made precise the hypothesis needed in~\cite[Lemma~13]{CL}. All results were checked by computer on every graph of the families up to a given order.

Several directions remain open.
\begin{enumerate}[leftmargin=1.5em]
\item \emph{Other circulant graphs.} Theorem~\ref{thm:general} applies to every circulant graph $C_n(S)$ whose translation group is normal in its automorphism group. For composite $n$ and larger groups $H$, the classes $Z^1(L)/B^1(L)$ remain to be described explicitly, as in Lemma~\ref{lem:classes}. It would also be interesting to treat the circulant graphs whose translation group is not normal, for which another cyclic normal subgroup may be used in Theorem~\ref{lem:compl}.
\item \emph{Twins and co-twins.} Lemma~\ref{lem:twins} reduces $\Phi_k$ for a circulant graph with twins to its twin quotient, which is a circulant graph of smaller order~\cite[Proposition~13]{CHS}. With the classification of the three-generator circulant graphs with twins in~\cite[Proposition~12]{CHS}, this should give $\theta$ and $\Phi_k$ for all of them. Circulant graphs with co-twins and triangles, such as $C_{18}(2,3,4,8)$, whose automorphism group has order $2592$~\cite[Example~12]{CHS}, are also natural candidates.
\item \emph{Cayley graphs of abelian groups.} We expect that the method of Section~\ref{sec:H4} extends, with the subgroup lattice of an abelian group in place of the divisor lattice of $n$, to the Cayley graphs $\mathrm{Cay}(A,\Omega)$ of abelian groups whose automorphism group is $L(A)\rtimes\Aut(A,\Omega)$, such as the us-Cayley graphs of~\cite{Mir}.
\item \emph{Edge colorings.} Determine the edge-distinguishing threshold $\theta'$ of~\cite{AS-edge}, and the number of non-equivalent distinguishing edge colorings, for two-generator circulant graphs and their subdivisions.
\item \emph{Proper colorings.} Determine the distinguishing chromatic number and the number of non-equivalent proper distinguishing colorings of these families.
\end{enumerate}

\paragraph{Declaration of generative AI and AI-assisted technologies in the writing process.} {During the preparation of this work, the author used Claude (Anthropic) to help draft and edit the text, to improve the English, and to write and run computer programs that check the computations independently. After using this tool, the author reviewed and edited the content as needed and takes full responsibility for the content of the publication.}

\end{document}